\documentclass[a4paper,12pt]{article}
\usepackage[margin=2.5cm]{geometry}

\ifdefined\pdftexversion
  \usepackage[T1]{fontenc}
  \usepackage[nomath]{lmodern}
  \InputIfFileExists{glyphtounicode-cmex.tex}{}{}
\fi

\usepackage{mathtools,amssymb,amsthm,mathrsfs}
\usepackage{booktabs,tabularx,enumitem,needspace}
\usepackage{tikz,caption,subcaption}
\usepackage[numbers,sort&compress]{natbib}
\usepackage[colorlinks=true,linkcolor=blue,citecolor=blue,urlcolor=blue]{hyperref}
\usepackage{bookmark}
\bookmarksetup{numbered=true}

\DeclareCaptionLabelSeparator{periodquad}{.\quad}
\DeclareMathOperator{\odd}{odd}
\newtheorem{thm}{Theorem}[section]
\newtheorem{conj}{Conjecture}[section]
\newtheorem{Lemma}[thm]{Lemma}

\title{The size of matchings in~1-planar graphs with~minimum degree~7}
\author{Sai Chen, Wei Li\thanks{Corresponding author. E-mail address: liw@nwpu.edu.cn.}\\
  \small School of Mathematics and Statistics,\\
  \small Northwestern Polytechnical University, Xi'an, Shaanxi, 710129, P. R. China.\\}
\date{}
\hypersetup{pdftitle={The size of matchings in 1-planar graphs with minimum degree 7},
  pdfauthor={Sai Chen, Wei Li},
  pdfsubject={The size of matchings in 1-planar graphs with minimum degree 7}}

\begin{document}
\maketitle
\setlength{\abovedisplayskip}{5pt plus 2pt minus 2pt}
\setlength{\belowdisplayskip}{5pt plus 2pt minus 2pt}
\setlength{\abovedisplayshortskip}{3pt plus 2pt}
\setlength{\belowdisplayshortskip}{5pt plus 2pt minus 2pt}

\begin{abstract}\linespread{1.10}\selectfont\exhyphenpenalty=10000\relax
A matching in a graph is a set of pairwise vertex-disjoint edges. A graph is $1$-planar if it admits a drawing in the plane in which each edge is crossed at most once. In 2022, Biedl and Wittnebel [\textit{J.~Graph Theory}, 99 (2022), pp.~\mbox{217--230}] established tight lower bounds on the matching number of simple $1$-planar graphs with minimum degrees $3$, $4$ and $5$. For simple $1$-planar graphs with order $n$, they conjectured lower bounds of $\frac{3n+4}{7}$ and $\frac{11n+12}{23}$ on the matching number for $1$-planar graphs with minimum degrees $6$ and $7$, respectively. Subsequently, Huang et al.~[\textit{SIAM J.~Discrete Math.}, 36 (2022), pp.~\mbox{2570--2584}] confirmed the first conjecture by showing that $\frac{3n+4}{7}$ is the best possible lower bound on the matching number of simple $1$-planar graphs of order $n$~\mbox{($n\ge36$)} with minimum degree~$6$. In this paper, we prove the second conjecture by verifying that every simple $1$-planar graph of order $n$~\mbox{($n\ge92$)} and minimum degree~$7$ has a matching of size at least $\frac{11n+12}{23}$, and this lower bound is tight.
\end{abstract}



\section{Introduction}\label{sec:intro}
All graphs considered in this paper are finite, undirected and loopless. Parallel edges are allowed only when explicitly stated. A \emph{matching} in a graph is a set of pairwise vertex-disjoint edges, and a matching of maximum cardinality is called a \emph{maximum matching}. The \emph{matching number} of a graph is the size of a maximum matching. The \emph{minimum degree} of a graph $G$, denoted by $\delta(G)$ or simply $\delta$, is the smallest of its vertex degrees. A graph is \emph{planar} if it can be drawn in the plane without edge crossings. By Euler's formula, every simple planar graph of order $n\ge3$ has minimum degree at most $5$. In 1979, Nishizeki and Baybars~\cite{NB} investigated lower bounds on the matching number of planar graphs with a given minimum degree. Their results imply the following bounds.
\Needspace{6\baselineskip}
\begin{thm}\cite{NB}\label{thm:planar-matching}
Every connected simple planar graph of order $n$ and minimum degree $\delta$ has a matching $M$ satisfying the following bounds.
\begin{enumerate}[label=\textup{(\roman*)},leftmargin=*,nosep,itemsep=2pt]
\item $|M|\ge\frac{n+2}{3}$ if $\delta=3$ and $n\ge10$.
\item $|M|\ge\frac{2n+3}{5}$ if $\delta=4$ and $n\ge16$.
\item $|M|\ge\frac{5n+6}{11}$ if $\delta=5$ and $n\ge34$.
\end{enumerate}
\end{thm}

In 2022, Biedl and Wittnebel~\cite{BW} investigated lower bounds on the matching number of simple $1$-planar graphs in terms of their order and minimum degree. A graph is \emph{$1$-planar} if it can be drawn in the plane with at most one crossing per edge. The notion of $1$-planarity was introduced in 1965 by Ringel~\cite{Ringel}. For surveys of $1$-planarity, see~\cite{KLM,Suzuki}. Every simple $1$-planar graph of order $n\ge3$ has at most $4n-8$ edges~\cite{PT}. Thus, its average degree is less than $8$ and its minimum degree is at most $7$. Biedl and Wittnebel~\cite{BW} established the following tight lower bounds on the matching number of simple $1$-planar graphs with minimum degree $3$, $4$ or $5$.
\Needspace{6\baselineskip}
\begin{thm}\cite{BW}\label{thm:bw}
Every simple $1$-planar graph of order $n$ and minimum degree $\delta$ has a matching $M$ satisfying the following bounds.
\begin{enumerate}[label=\textup{(\roman*)},leftmargin=*,nosep,itemsep=2pt]
\item $|M|\ge\frac{n+12}{7}$ if $\delta=3$ and $n\ge7$.
\item $|M|\ge\frac{n+4}{3}$ if $\delta=4$ and $n\ge20$.
\item $|M|\ge\frac{2n+3}{5}$ if $\delta=5$ and $n\ge21$.
\end{enumerate}
\end{thm}
Biedl and Wittnebel~\cite[Lemma~8]{BW} constructed simple $1$-planar graphs of minimum degree $6$ and arbitrarily large order $n$ in which every matching has size at most $\frac{3n+4}{7}$. This construction suggests the following refinement of~\cite[Conjecture~1]{BW}.
\begin{conj}\cite{BW}\label{conj:six}
There exists an integer $N$ such that every simple $1$-planar graph of order $n\ge N$ and minimum degree $6$ has a matching of size at least $\frac{3n+4}{7}$.
\end{conj}
Huang et al.~\cite{HOD} confirmed Conjecture~\ref{conj:six} by proving the following result.
\begin{thm}\cite{HOD}\label{thm:hod}
Every simple $1$-planar graph of order $n\ge36$ and minimum degree $6$ has a matching of size at least $\frac{3n+4}{7}$. This bound is tight.
\end{thm}
For the remaining case of minimum degree~$7$, Biedl and Wittnebel~\cite[Lemma~9]{BW} constructed simple $1$-planar graphs of arbitrarily large order $n$ in which every matching has size at most $\frac{11n+12}{23}$. They asked whether this bound is tight. Huang et al.~\cite[Conjecture~2]{HOD} also stated the conjecture as follows.
\begin{conj}\cite{BW,HOD}\label{conj:seven}
There exists an integer $N$ such that every simple $1$-planar graph of order $n\ge N$ and minimum degree $7$ has a matching of size at least $\frac{11n+12}{23}$.
\end{conj}
In this paper, we focus on the corresponding lower bound for the size of a maximum matching in a simple $1$-planar graph with minimum degree $7$. Our main result is as follows.
\begin{thm}\label{thm:main}
Every simple $1$-planar graph of order $n\ge92$ and minimum degree $7$ has a matching of size at least $\frac{11n+12}{23}$. This bound is tight.
\end{thm}
Theorem~\ref{thm:main} confirms Conjecture~\ref{conj:seven} with $N=92$. Since every simple $1$-planar graph has minimum degree at most $7$, this settles the last remaining case. Together, Theorems~\ref{thm:bw}--\ref{thm:main} give sharp linear lower bounds on the matching number of simple $1$-planar graphs of sufficiently large order for each minimum degree from $3$ to $7$.

Let $V(G)$ and $E(G)$ denote the vertex set and the edge set of a graph $G$, respectively. A component of odd order is called an \emph{odd component}, and $\odd(G)$ denotes the number of odd components of $G$. For $A\subseteq V(G)$, let $G[A]$ be the subgraph of $G$ induced by $A$ and let $G\setminus A=G[V(G)\setminus A]$. For disjoint vertex sets $A$ and $B$, $E_G(A,B)$ is the set of edges with one endvertex in $A$ and the other in $B$.
We denote the degree of a vertex $v$ in $G$ by $\deg_G(v)$, or simply by $\deg(v)$ when $G$ is understood. For other terminology and notation, see~\cite{BM,LP}.

In Section~\ref{sec:notation}, we give the basic definitions and notation for $1$-planar graphs and their drawings, and in Section~\ref{sec:prelim} we establish several structural properties of these graphs. Section~\ref{sec:main-proof} is devoted to the proof of Theorem~\ref{thm:main}. The \mbox{Tutte--Berge} theorem reduces the problem to bounding the number of components of odd order left after deleting an arbitrary vertex set $S$. For each such component with fewer than~$23$ vertices, we count selected edges joining it to $S$ in two ways. If these counts alone are insufficient, we show how to separate two vertices of $S$ in an auxiliary graph. Applying the same counting argument to each resulting component yields a sharper lower bound on the matching number of simple $1$-planar graphs of order $n$~\mbox{($n\ge92$)} and minimum degree~$7$.

\section{Definitions and notations on 1-planar graphs}\label{sec:notation}
\enlargethispage*{\baselineskip}
In this section, we introduce some basic concepts related to $1$-planar graphs. A \emph{drawing} $D$ of $G$ assigns points to vertices and curves to edges. All drawings are assumed to be \emph{good} (see, e.g.,~\cite{Schaefer}, for a detailed discussion), which means, among other things, that no two vertices coincide, no edge intersects itself or passes through a nonincident vertex, and no three edges meet except at a common endvertex. Any two nonparallel edges intersect in at most one point, which is either a common endvertex or a proper crossing. (Parallel edges meet only at their two common endvertices.) For the following definitions, fix a $1$-planar drawing $D$ of $G$ on the sphere. An edge is \emph{clean} if it is uncrossed in $D$, and a cycle is clean if all its edges are clean. For a subgraph $H$ of $G$, let $D|_H$ denote the \emph{restricted drawing} of $H$ induced by $D$. An edge crossed in $D$ may be clean in $D|_H$.
The \emph{planarization} $D^\times$ of $D$ is the plane graph obtained by replacing each crossing of $D$ with a new vertex of degree four~\cite{BW,HOD}. These new vertices are called \emph{crossing vertices}. In a plane graph, the \emph{degree} of a face is the number of edges on its boundary, counted with multiplicity. A face of degree $i$ is called an \emph{$i$-face}. A $3$-face is also called a \emph{triangular face}. A face of $D^\times$ is \emph{true} if all its vertices are original vertices of $G$ and \emph{false} otherwise. The drawing $D$ is called \emph{triangulated} if every face of $D^\times$ is triangular (see~\cite{Biedl,BWmax}). A triangulated drawing is \emph{simple} if it has no parallel edges.

The \emph{planar skeleton} of $D$, denoted by $\mathscr{S}(D)$, is obtained from $D^\times$ by deleting all crossing vertices and their incident edges (Figure~\ref{fig:star-skeleton}). The \emph{clean degree} $d_0(v)$ of $v\in V(G)$ is its degree in $\mathscr{S}(D)$, and its \emph{full degree} is $\deg_G(v)$. If $D$ is triangulated, the four false triangular faces incident with each crossing vertex of $D^\times$ correspond to a \emph{kite} in $D$. Thus, every face of $\mathscr{S}(D)$ is either a $3$-face or a $4$-face. For each $v\in V(G)$, let $\tau(v)$ denote the number of true $3$-faces of $D^\times$ incident with $v$.
The \emph{star} of $v$ is the union of all closed faces of $\mathscr{S}(D)$ that contain $v$. Suppose that $D$ is simple and triangulated and that $G$ has at least five vertices. Each $3$-face of $\mathscr{S}(D)$ incident with $v$ contributes one edge to the boundary of the star of $v$, and each incident $4$-face contributes a path of length two whose internal vertex is joined to $v$ by a crossed edge. Since $G$ is simple, this boundary is a clean cycle through all the neighbors of $v$ in their cyclic order around $v$ in $D$. We call this cycle of length $\deg_G(v)$ the \emph{link} of $v$ and denote it by $L_G(v)$.

Deleting the clean edges from $D^\times$ while retaining all vertices gives a plane graph whose faces are the \emph{chambers} of $D$. A vertex of $G$ \emph{touches} a chamber if it lies on its boundary. Two distinct vertices of $G$ touch a common chamber if and only if they can be joined by a curve whose interior avoids all vertices and crossed edges.
In a triangulated drawing, triangles merge along clean edges. Each false triangle has only one clean side. Hence two false triangles sharing a clean edge form a chamber touched only by the endvertices of that edge (Figure~\ref{fig:star-chamber}). In every other chamber, the true triangles are connected through shared sides and their vertices are precisely those touching the chamber.

\begin{figure}[!t]
\centering
\renewcommand{\thesubfigure}{(\alph{subfigure})}
\captionsetup[subfigure]{labelformat=simple,labelsep=none,skip=3pt,hypcap=true}
\foreach \i/\panel in {0/kites,1/skeleton,2/chamber}{%
  \begin{subfigure}[b]{4.8cm}
    \centering
    \begin{tikzpicture}[line cap=round,line join=round,semithick,
                        every node/.style={font=\small,inner sep=2pt}]
      \coordinate (v) at (0,0);
      \foreach \j in {0,1,2,3,4,5}
        \coordinate (p\j) at ({90+60*\j}:1.62);
      \ifnum\i=2
        \fill[black!18] (v)--(150:.81)--(p0)--(30:.81)--cycle;
      \else
        \draw (v)--(p0) (v)--(p2) (v)--(p4);
        \ifnum\i=1
          \draw[line width=1.5pt] (p0)--(p1)--(p2)--(p3)--(p4)--(p5)--cycle;
        \else
          \draw (p0)--(p1)--(p2)--(p3)--(p4)--(p5)--cycle;
        \fi
      \fi
      \ifnum\i=1\else
        \draw (p0)--(p2)--(p4)--cycle (v)--(p1) (v)--(p3) (v)--(p5);
      \fi
      \ifnum\i=2
        \foreach \ang in {30,150,270}
          \draw[fill=white,line width=.55pt] (\ang:.81) circle (1.85pt);
      \fi
      \foreach \k in {v,p0,p1,p2,p3,p4,p5} \fill (\k) circle (1.85pt);
      \node at (0:.375) {$v$};
      \node[above=2.8pt] at (p0) {$u$};
    \end{tikzpicture}
    \caption{}\label{fig:star-\panel}
  \end{subfigure}%
}
\caption{(a) Three kites at $v$. (b) $L_G(v)$ in bold. (c) A chamber (crossings circled).}\label{fig:star}
\end{figure}
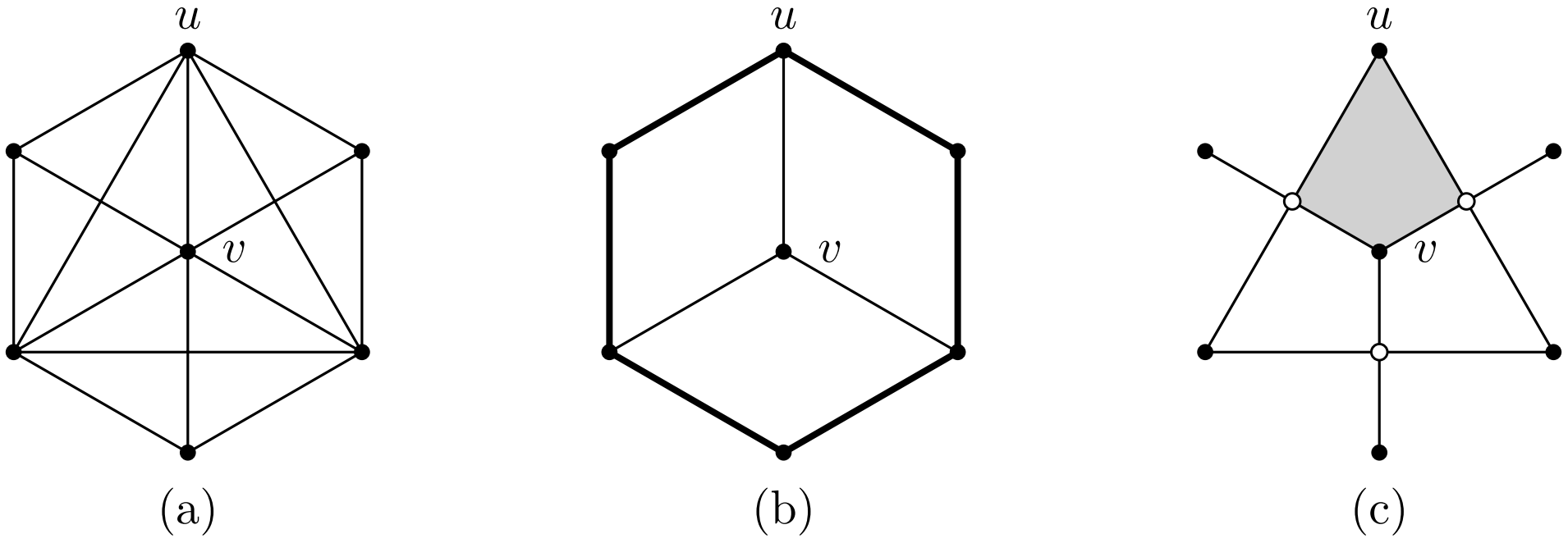
\vspace{-0.5\baselineskip}

%%%%%%%%%%%%%%%%%%%%%%%%%%%%%%%%%%%%%%%%%%%%%%%%%%%%%%%
\section{Preliminary results}\label{sec:prelim}
%%%%%%%%%%%%%%%%%%%%%%%%%%%%%%%%%%%%%%%%%%%%%%%%%%%%%%%%%%
In this section, we recall results used in the proof of Theorem 1.4 and prove several lemmas
on 1-planar graphs. We begin with the \mbox{Tutte--Berge} formula, which relates the matching number to the number of odd components left by vertex deletion.

\begin{Lemma}\cite{Berge}\label{lem:tb}
Let $M$ be a maximum matching of a graph $G$ of order $n$. Then
\[
 |M|=\frac12\min_{S\subseteq V(G)}\bigl\{n+|S|-\odd(G\setminus S)\bigr\}.
\]
\end{Lemma}
The next lemma gives lower bounds on the order of simple $1$-planar graphs with minimum degree~$7$.
\begin{Lemma}\cite{Biedl,HZD}\label{lem:min-order}
Any simple $1$-planar graph with minimum degree $7$ has at least $24$ vertices. If its order is odd, then it has at least $29$ vertices.
\end{Lemma}
In the proof of Claim~\ref{cl:budget}, we use the following result of Biedl and Wittnebel~\cite{BW} on independent sets in simple $1$-planar graphs.
\begin{Lemma}\cite{BW}\label{lem:independent}
Let $T$ be a nonempty independent set in a simple $1$-planar graph $G$ such that $\deg_G(t)\ge3$ for every $t\in T$. For each integer $d\ge3$, let
\[
 T_d=\{t\in T:\deg_G(t)=d\}.
\]
Then
\[
 2|T_3|+\sum_{d\ge4}(3d-6)|T_d|\le12|V(G)\setminus T|-24.
\]
\end{Lemma}
In Claim~\ref{cl:budget}, we also need an upper bound on the number of edges in a simple planar bipartite graph. This bound follows directly from Euler's formula.
\begin{Lemma}\cite{BM,BW}\label{lem:bipartite-plane}
Any simple planar bipartite graph with $n\ge3$ vertices has at most $2n-4$ edges.
\end{Lemma}
To prove Claim~\ref{cl:separate}, we use the following edge version of Menger's theorem.
\begin{Lemma}\cite{BM}\label{lem:edge-paths}
Let $u$ and $v$ be distinct vertices of a multigraph $G$. Then the maximum number of pairwise edge-disjoint $uv$-paths equals the minimum number of edges whose deletion separates $u$ and $v$.
\end{Lemma}
An \emph{edge-coloring} of a graph assigns a color to each edge. Adjacent edges may have the same color. A subgraph is \emph{rainbow} if its edges have pairwise distinct colors. In the proof of Lemma~\ref{lem:plane}, we use Suzuki's criterion~\cite{KSuzuki} for the existence of a rainbow spanning tree.
\begin{Lemma}\cite{KSuzuki}\label{lem:rainbow}
Let $G$ be a connected edge-colored graph of order $n$. Then $G$ has a rainbow spanning tree if and only if, for each integer $r$ with $1\le r\le n-2$, deleting all edges of any $r$ colors leaves at most $r+1$ components.
\end{Lemma}

Let $H$ be a graph and $Y$ a nonempty subset of $V(H)$. A \emph{partition} $\mathcal P$ of $Y$ is a family of pairwise disjoint nonempty sets, called \emph{parts}, whose union is $Y$. Let $|\mathcal P|$ denote the number of parts and $e_{H[Y]}(\mathcal P)$ the number of edges of $H[Y]$ joining distinct parts. We consider sets $Y$ satisfying
\begin{equation}\label{eq:parts}
 e_{H[Y]}(\mathcal P)\ge2(|\mathcal P|-1)
 \quad\text{for every partition $\mathcal P$ of $Y$}.
\end{equation}
The next lemma gives a plane subgraph containing vertex-disjoint trees. In the proof of Claim~\ref{cl:budget}, we contract these trees to obtain a simple planar bipartite graph.
\Needspace{9\baselineskip}
\begin{Lemma}\label{lem:plane}
Let $H$ be a simple graph with a given $1$-planar drawing. Let $S,Y_1,\ldots,Y_z$ be pairwise disjoint subsets of $V(H)$ such that each $Y_i$ is nonempty and satisfies~\eqref{eq:parts}. For each $x\in S$ and each~$i$, choose an arbitrary set of at most two edges joining $x$ to $Y_i$. For every such choice, the given drawing contains a plane subgraph $P$ with the following properties.
\begin{enumerate}[label=\textup{(\roman*)},leftmargin=*,nosep,itemsep=2pt]
\item $P[Y_i]$ is a spanning tree of $H[Y_i]$ for each $i$.
\item $P$ contains at least half of the chosen edges in total.
\item $P$ contains at most one edge from each $x\in S$ to each $Y_i$.
\end{enumerate}
\end{Lemma}
\begin{proof}
Give each crossing pair of edges its own color and each clean edge a new color. First pair any two chosen edges from the same $x\in S$ to the same $Y_i$. Pair the remaining chosen edges arbitrarily, leaving at most one unpaired. Construct a graph $J$ starting with an edge $aa'$ of a new color. For each $i$, identify a vertex of a copy of $H[Y_i]$ with $a$. Represent each pair by a path $ava'$ through a new vertex $v$ and any unpaired edge by a pendant edge at $a$, preserving the original colors.

By~\eqref{eq:parts}, each $H[Y_i]$ is connected, and hence so is $J$. Delete all edges of any $r\ge0$ colors other than that of $aa'$. Let $t$ count the components not containing $a$. A copy of $H[Y_i]$ split into $j$ components contributes $j-1$ to $t$ and loses at least $2(j-1)$ edges by~\eqref{eq:parts}. Since $aa'$ remains, all other components counted by $t$ are isolated vertices. Each such vertex requires two deletions, except for the pendant vertex, if present. Each color occurs at most twice, since no edge of $H$ is represented twice. Thus, $2t-1\le2r$, so $t\le r$. Deleting $aa'$ as well creates at most one further component. By Lemma~\ref{lem:rainbow}, $J$ has a rainbow spanning tree $T$. We construct $P$ on $V(H)$ as follows.
\begin{enumerate}[label=\textup{(\roman*)},leftmargin=*,nosep,itemsep=2pt]
\item Take $P[Y_i]$ to be the restriction of $T$ to the copy of $H[Y_i]$. It is a spanning tree since the copy meets the rest of $J$ only at $a$.
\item At each vertex representing a pair or an unpaired edge, take one incident edge of $T$ and add its counterpart to $P$. Thus, $P$ contains at least half of the chosen edges.
\item Two chosen edges from the same $x$ to the same $Y_i$ form a pair, so only one is retained.
\end{enumerate}
Since $T$ is rainbow, the edges of $P$ have distinct colors and hence do not cross.
\end{proof}

We examine how vertices of degree below~$7$ affect the order bound in Lemma~\ref{lem:min-order}. Let $D$ be a triangulated $1$-planar drawing of a connected multigraph $H$ with $n$ vertices. Let $t$ denote the number of true faces of $D^\times$. Recall that $d_0(v)$ denotes the degree of $v$ in $\mathscr{S}(D)$ and $\tau(v)$ the number of true $3$-faces of $D^\times$ incident with $v$. Of the $f$ faces of $\mathscr{S}(D)$, $t$ are triangular and the rest are $4$-faces. Thus, $2|E(\mathscr{S}(D))|=4f-t$, and Euler's formula gives $\sum_v d_0(v)=4n-8+t$. Each of the $d_0(v)-\tau(v)$ incident $4$-faces accounts for one crossed edge at $v$. Summing over the vertices and using $\sum_v\tau(v)=3t$, we obtain
\begin{equation}\label{eq:kite}
 \sum_v(d_0(v)-4)=t-8,\qquad \deg(v)=2d_0(v)-\tau(v),\qquad |E(H)|=4n-8-\frac{t}{2}.
\end{equation}
Following Biedl and Wittnebel~\cite{BW}, we call $d_{\mathrm w}(v)=\deg(v)+d_0(v)$ the \emph{crossing-weighted degree} of $v$. By~\eqref{eq:kite}, $2d_{\mathrm w}(v)=3\deg(v)+\tau(v)$. In particular, $\deg(v)$ and $\tau(v)$ have the same parity. Thus,
\begin{equation}\label{eq:cost}
 \sum_v d_{\mathrm w}(v)=12n-24\qquad\text{and}\qquad d_{\mathrm w}(v)=\bigl\lceil\tfrac32\deg(v)\bigr\rceil+\bigl\lfloor\tfrac12\tau(v)\bigr\rfloor.
\end{equation}
The term $\lfloor\tau(v)/2\rfloor$ in~\eqref{eq:cost} is the maximum number of disjoint pairs of true $3$-faces incident with $v$. A true $3$-face may be used once at each of its three vertices. In Section~\ref{sec:main-proof}, we apply the next lemma to a connected subgraph together with selected neighbors, called roots. For $x\in\mathbb R$, let $x_+=\max\{x,0\}$. The \emph{deficit} of a vertex $v$ in a graph $G$ is $(7-\deg_G(v))_+$.
\begin{Lemma}\label{lem:credit}
Let $R$ be an independent set of $r\ge0$ vertices in a simple $1$-planar graph~$G$. We call the vertices in $R$ \emph{roots} and all other vertices \emph{ordinary}. Suppose that the roots have positive degrees $d_1,\ldots,d_r$ and that $G\setminus R$ is connected with $j\ge3$ vertices. Let
\[
 \beta=\sum_{v\in V(G)\setminus R}(7-\deg_G(v))_+
\]
be the total deficit of the ordinary vertices in $G$. Then
\begin{equation}\label{eq:credit}
 j+2\beta+\sum_{i=1}^r\min\{2d_i,5\}\ge24.
\end{equation}
Moreover, if $r>0$, then $j+2\beta+5r\ge25$.
\end{Lemma}
\begin{proof}
We first delete all roots of degree at most two. This leaves $r'$ roots and a total deficit $\beta'$ on the ordinary vertices. Since each deleted edge increases the deficit by at most one, $\beta'\le\beta+\sum_{d_i\le2}d_i$. Each remaining root has a neighbor in the connected graph $G\setminus R$. Choose a $1$-planar drawing of the remaining graph with as few crossings as possible. Triangulate by adding clean edges, allowing parallel edges. On a facial walk of length at least four in the planarization, join the vertices immediately before and after a crossing vertex if one occurs. Otherwise, join two distinct vertices two steps apart. Without such a pair the walk would alternate between two vertices and bound a $2$-face. Let $D$ be the resulting drawing and $H$ its graph.

We claim that $d_0(v)\ge3$ whenever $\deg_H(v)\ge3$. First observe that no crossed edge has a parallel copy. Such a copy would be an added clean edge along which we could redraw the crossed edge to eliminate a crossing. If $\deg_H(v)\ge3$ but $d_0(v)\le2$, then~\eqref{eq:kite} gives $d_0(v)=2$ and $v$ lies on a $4$-face of $\mathscr{S}(D)$. Let $x,y$ be the neighbors of $v$ on this face. The corresponding kite has diagonal $xy$. The other face at $v$ supplies a second edge $xy$, either as a side or as a diagonal, a contradiction.

To prove~\eqref{eq:credit}, we estimate the contributions to the sum in~\eqref{eq:cost}. Let $a$ be the number of cubic roots in $H$. Every other root has crossing-weighted degree at least $4+3=7$. For each cubic root $v$,~\eqref{eq:kite} gives $d_0(v)=\tau(v)=3$, so $d_{\mathrm w}(v)=6$. Since $v$ had degree at least three before triangulation, it gained no edges and all its neighbors are ordinary. At each neighbor $u$ of $v$, pair the two true $3$-faces incident with $uv$. These pairs are disjoint at each vertex, since no triangular face contains two cubic roots. Since adding edges cannot increase the deficit and $\lceil3d/2\rceil\ge11-2(7-d)_+$, the ordinary vertices contribute at least $11j-2\beta'+3a$, including the $3a$ pairs just counted. The roots contribute at least $6a+7(r'-a)=7r'-a$. Thus,~\eqref{eq:cost} gives
\[
 12(j+r')-24\ge(11j-2\beta'+3a)+(7r'-a).
\]
Using the bound on $\beta'$, we obtain
\[
 24+2a\le j+2\beta'+5r'\le j+2\beta+\sum_{i=1}^r\min\{2d_i,5\},
\]
which proves~\eqref{eq:credit}.

It remains to rule out $j+2\beta+5r=24$ when $r>0$. Equality forces $a=0$ and excludes deleted roots, since each such root contributes $2d_i<5$. All individual lower bounds must be attained. In particular, $\tau(v)\le1$ at each ordinary vertex $v$ and $d_{\mathrm w}(v)=7$ at each root $v$. Thus, each root $v$ has $\deg_H(v)=4$, $d_0(v)=3$ and $\tau(v)=2$. The two true $3$-faces at $v$, say $uvx$ and $uvy$, therefore share a clean edge $uv$. Since $\tau(u)\ge2$, $u$ is also a root. At each of $u$ and $v$, the unique incident $4$-face of $\mathscr{S}(D)$ has $x$ and $y$ as opposite vertices. The two kites coincide since their diagonal $xy$ has no parallel copy and is crossed only once. The other diagonal would then be a crossed copy of the clean edge $uv$, a contradiction.
\end{proof}

To bound the length of a clean cycle, we count clean edges joining it to vertices on one side. Let $D$ be a triangulated $1$-planar drawing of a connected simple graph $G$, with $t$ true faces in $D^\times$. Vertices adjacent in $\mathscr{S}(D)$ are \emph{clean neighbors}. For each induced subgraph $A$ of $\mathscr{S}(D)$, let $b_A$ count the clean edges with exactly one endvertex in $V(A)$. Let $h_A=\sum_{v\in V(A)}(d_0(v)-4)$ and $\Psi(A)=b_A+h_A$. For $U\subseteq V(G)$, let $H=\mathscr{S}(D)\setminus U$ and $e(U)=|E(\mathscr{S}(D)[U])|$. Summing clean degrees over $U$ and $V(H)$ separately and using~\eqref{eq:kite} gives
\begin{equation}\label{eq:clean-cut}
 \Psi(H)=4|U|+t-8-2e(U)=4|V(H)|+2h_H-2|E(H)|.
\end{equation}
Thus, moving a vertex with $r$ clean neighbors in $U$ from $H$ to $U$ changes $\Psi(H)$ by $4-2r$. The next lemma bounds $\Psi(H)$ from below when all vertices outside $U$ have degree at least seven in $G$.

\begin{Lemma}\label{md-innercut}
Let $D$ be a triangulated $1$-planar drawing of a connected simple graph~$G$. Let $U$ be a nonempty subset of $V(G)$ such that $\mathscr{S}(D)[U]$ is connected. Suppose that $H=\mathscr{S}(D)\setminus U$ has $n$ vertices, each of degree at least seven in $G$. Then $\Psi(H)\ge4$ if $n=1$, $\Psi(H)\ge6$ if $n\in\{2,3\}$, and $\Psi(H)\ge8$ if $4\le n\le17$. If $7\le n\le11$, the last bound improves to $\Psi(H)\ge10$.
\end{Lemma}
\begin{proof}
We first derive the face counts needed here and in Lemma~\ref{lem:disk}. These counts require no upper bound on $n$ or $\Psi(H)$. By~\eqref{eq:kite}, every $v\in V(H)$ satisfies $d_0(v)\ge4$ and $\tau(v)\le1+2(d_0(v)-4)$. For each induced subgraph $A$ of $H$, let $t_A$ count the $3$-faces of $\mathscr{S}(D)$ with all three vertices in $A$. Let
\[
 Z(A)=\Psi(A)-2h_A+2t_A.
\]
By~\eqref{eq:clean-cut},
\[
 Z(A)=4|V(A)|-2|E(A)|+2t_A,
\]
so both $\Psi$ and $Z$ are even and additive over components. Counting incidences of true $3$-faces with $V(H)$ gives
\[
 3t_H\le\sum_{v\in V(H)}\tau(v)\le n+2h_H.
\]

The skeleton is connected, since each crossed edge can be replaced by two sides of its kite. Suppose that $\mathscr{S}(D)\setminus V(A)$ is connected. For each component $B$ of $A$, take the face of $B$ containing $\mathscr{S}(D)\setminus V(A)$ as its outer face. All other components of $A$ lie in this face, since each has an edge to $\mathscr{S}(D)\setminus V(A)$. Let $\ell_B$ be the length of the outer walk of $B$, zero for an isolated vertex. Since $B$ is induced, its $f$ bounded faces are faces of $\mathscr{S}(D)$, so $2|E(B)|=\ell_B+4f-t_B$. Euler's formula gives $Z(B)=4+\ell_B+t_B$. If $B$ contains a cycle, then $\ell_B\ge3$, so $Z(B)\ge8$ by parity.

Suppose for now that $H$ is connected and has an interior vertex. For a connected plane graph $A$, let $A^\circ$ denote the graph obtained by deleting its outer vertices. Let $W$ be the set of outer vertices of $H$, $K=H^\circ$, $u=|W|$ and $m=|V(K)|=n-u$. Let $\rho_H=\ell_H-u\ge0$ and $g_H=|E(H[W])|-u$. The graph $H[W]$ has the same outer walk as $H$, so it is connected and has $g_H+1$ bounded faces by Euler's formula. At least one contains a vertex of $K$, so $g_H\ge0$. All $b_H$ clean edges from $U$ to $H$ end in $W$. Since $b_H>0$, $\mathscr{S}(D)[U\cup W]$ is connected. Also,
\[
 e(U\cup W)=e(U)+b_H+u+g_H.
\]
Applying~\eqref{eq:clean-cut} to $U\cup W$ and using $Z(H)=4+u+\rho_H+t_H$ gives
\begin{equation}\label{eq:boundary}
 \Psi(K)=2u+2h_H-\Psi(H)-2g_H=Z(H)-8-2(\rho_H+g_H).
\end{equation}

To bound $Z(K)$, we count incidences of bounded $3$-faces of $H$ with vertices of $K$. Each such face disjoint from $K$ is a bounded face of $H[W]$ containing no vertex of $K$. Thus, at least $t_H-g_H$ bounded $3$-faces of $H$ meet $K$. Of these, $t_K$ contribute three incidences each and the others at least one each. Hence
\[
 t_H-g_H+2t_K\le\sum_{v\in V(K)}\tau(v)\le m+2h_K.
\]
It follows that
\[
 Z(K)\le\Psi(K)+m+g_H-t_H.
\]
By~\eqref{eq:boundary},
\[
 \begin{aligned}
 \Psi(K)&=u+t_H-4-\rho_H-2g_H\\
 \text{and}\qquad u-g_H&=\tfrac12(\Psi(H)+\Psi(K))-h_H.
 \end{aligned}
\]
Substituting these identities in turn and using $h_K\le h_H$ and $\rho_H\ge0$, we obtain
\begin{equation}\label{eq:peelA}
 Z(K)\le n-4-\rho_H-g_H\le m-4+\tfrac12\bigl(\Psi(H)+\Psi(K)\bigr)-h_K.
\end{equation}

We now prove the lemma by induction on $n$. For $4\le n\le17$, we also prove that $\Psi(H)\le8$ implies $Z(H)\ge\min\{n+4,14\}$. For $1\le n\le3$,~\eqref{eq:clean-cut} gives $\Psi(H)\ge4n-2\binom n2$ since $h_H\ge0$. Assume that $4\le n\le17$. If $H$ is disconnected, each component has a clean edge to $U$. Thus, $\mathscr{S}(D)\setminus V(A)$ is connected for each component $A$. By induction, $\Psi(A)\ge4$, with $\Psi(A)\ge6$ if $|V(A)|\ge2$. Since $n\ge4$, summing over the components gives $\Psi(H)\ge10$. By parity, we may therefore assume that $H$ is connected and $\Psi(H)\le8$.

Suppose first that every vertex of $H$ lies on its outer walk. Then $\ell_H\ge n$, so
\[
 Z(H)\ge n+4\qquad\text{and}\qquad \Psi(H)=4+\ell_H+2h_H-t_H\ge4+\tfrac23(n+2h_H).
\]
Thus, $\Psi(H)=8$ and $n\le6$.

Now suppose that $H$ has an interior vertex. Since $\Psi(H)\le8$,~\eqref{eq:clean-cut} and~\eqref{eq:peelA} give
\[
 4m-2|E(K)|+2t_K=Z(K)\le3m-|E(K)|.
\]
Thus, $|E(K)|\ge m+2t_K\ge m$, so some component of $K$ contains a cycle. Hence $Z(K)\ge8$, and~\eqref{eq:peelA} gives $n\ge Z(K)+4\ge12$. Since $3\le m<n$, induction gives $\Psi(K)\ge6$, so by~\eqref{eq:boundary}, $Z(H)\ge8+\Psi(K)\ge14$. It remains to rule out $\Psi(H)\le6$. In this case, $3t_H\le n+2h_H$ and $n\le17$ give
\[
 Z(H)\le6+\tfrac23(n-h_H)<18.
\]
By parity, $Z(H)\le16$, so~\eqref{eq:boundary} gives $\Psi(K)\le8$. Hence by~\eqref{eq:peelA}, $Z(K)\le\min\{m+3,13\}$. Since $Z(K)\ge8$, we have $5\le m<n$. Applying the induction hypothesis with $U\cup W$ in place of $U$ gives $Z(K)\ge\min\{m+4,14\}$, a contradiction.
\end{proof}

\newtheorem{claim}{Claim}[section]
\newenvironment{claimproof}{\renewcommand{\qedsymbol}{\ensuremath{\diamond}}\begin{proof}}{\end{proof}}

We call a vertex \emph{deficient} if its degree is less than $7$. We apply Lemma~\ref{md-innercut} to bound the length of a clean cycle enclosing only vertices of degree at least seven. In Lemma~\ref{lem:marks}, this cycle will be the link of a deficient vertex $v$, and we shall use the disk that does not contain $v$.
\Needspace{6\baselineskip}
\begin{Lemma}\label{lem:disk}
Let $D$ be a triangulated $1$-planar drawing of a connected simple graph~$G$. Suppose that a clean cycle of length $k$ in $D$ bounds a disk $\Delta$ with $n\ge2$ interior vertices, each of degree at least seven in $G$. Then $k\ge7$ if $n+k\le22$, and $k\ge8$ if $n+k\le21$.
\end{Lemma}
\begin{proof}
Among all counterexamples in $D$, choose a disk $\Delta$ minimal under inclusion. Write $P=n+k$ for the number of vertices in $\Delta$. Then $P\le22$, $k\le7$ and $P+k\le28$, since $P\le21$ when $k=7$. Call the boundary cycle of $\Delta$ the \emph{rim}. We shall find a clean cycle of length at most six enclosing just one vertex. Every proper subdisk of $\Delta$ has at most $P$ vertices. Hence, by minimality, one bounded by a clean cycle of length at most $\max\{6,k\}$ has at most one interior vertex. If the length is at most six, it has none, since all neighbors of a lone interior vertex would lie on the cycle. Thus, the rim has no clean chord in $\Delta$. Such a chord would divide $\Delta$ into two disks of boundary length at most $k-1\le6$, neither containing an interior vertex.

Let $H$ be the subgraph of $\mathscr{S}(D)$ induced by the interior vertices. Using the notation from the proof of Lemma~\ref{md-innercut}, we first compute $Z(H)$. Every vertex outside $\Delta$ has a path to the rim in $\mathscr{S}(D)$ avoiding $H$. Thus, $\mathscr{S}(D)\setminus V(H)$ is connected. For $i=1,2$, let $a_i$ denote the number of true $3$-faces in $\Delta$ with exactly $i$ vertices on the rim. Let
\[
 \eta=a_1+\sum_{v\in V(H)}(\deg_G(v)-7)\ge a_1.
\]
Since the rim has no clean chord in $\Delta$, the number $e$ of clean edges in $\Delta$ satisfies \mbox{$2e=4n+h_H+b_H+2k$}. Every true $3$-face in $\Delta$ meets $H$. Euler's formula gives $e-P+1$ faces inside the rim. Their total boundary length is $2e-k$, so
\[
 t_H+a_1+a_2=4(e-P+1)-(2e-k)=\Psi(H)+4-k.
\]
Counting incidences of these $3$-faces with $V(H)$ and using~\eqref{eq:kite} gives
\[
 3t_H+2a_1+a_2=\sum_{v\in V(H)}\tau(v)=n+2h_H+a_1-\eta.
\]
Subtracting the first count from the second yields
\[
 Z(H)=\Psi(H)-2h_H+2t_H=P-4-\eta.
\]

\Needspace{5\baselineskip}
\begin{claim}\label{cl:disk-H}
We have $k\ge5$, and $H$ is connected with $\delta(H)\ge2$ and an interior vertex.
\end{claim}
\begin{claimproof}
We first show that some component $A$ of $H$ has an interior vertex. Otherwise, the outer walk of each nontrivial component $B$ visits every vertex of $B$, so $Z(B)\ge4+|V(B)|$. Each isolated vertex contributes four. Since $n\ge2$, this gives $Z(H)\ge n+4>P-4$, a contradiction. As $A$ has at least three outer vertices, $n\ge4$.

To prove $k\ge5$, suppose that $k\le4$. Let $F$ be a face of $\mathscr{S}(D)$ in $\Delta$ incident with a rim edge. Since $n>0$ and the rim has no clean chord in $\Delta$, at least one vertex of $F$ lies off the rim. As $F$ has at most four sides, its boundary meets the rim in a path of one or two edges. Replacing this path by the remaining sides of $F$ gives a proper subdisk of boundary length at most $k+2\le6$. This subdisk has at least $n-2\ge2$ interior vertices, contrary to minimality.

To bound $\delta(H)$, suppose that $v\in V(H)$ has two nonconsecutive clean neighbors on the rim. The two edges to these neighbors split $\Delta$ into two disks of boundary length at most $k$. By minimality, each has at most one interior vertex, yet together they have $n-1\ge3$. Since $k\ge5$, each vertex of $H$ has at most two clean neighbors on the rim. Thus, $\deg_H(v)\ge d_0(v)-2\ge2$ for all $v\in V(H)$ by~\eqref{eq:kite}. Each component therefore contains a cycle and contributes at least eight to $Z(H)$. For the component $A$ above, $1\le|V(A^\circ)|\le n-3\le14$ since $k\ge5$. Every component of $H$ has a clean edge to the rim, so $\mathscr{S}(D)\setminus V(A^\circ)$ is connected. By~\eqref{eq:boundary} and Lemma~\ref{md-innercut}, $Z(A)\ge8+\Psi(A^\circ)\ge12$. A second component would give $Z(H)\ge12+8>P-4$.
\end{claimproof}

Let $W$ be the set of outer vertices of $H$, $K=H^\circ=H\setminus W$ and $m=|V(K)|$ (Figure~\ref{fig:layers}, left). By Claim~\ref{cl:disk-H}, $n\le17$ and $1\le m\le n-3\le14$. From
\[
 Z(H)=4+n-m+\rho_H+t_H=P-4-\eta
\]
we obtain $m=t_H+8-k+\eta+\rho_H$. Since $Z(K)$ is even,~\eqref{eq:boundary} and~\eqref{eq:peelA} give
\begin{equation}\label{eq:peelB}
 \Psi(K)=P-12-\eta-2(\rho_H+g_H)\le10\qquad\text{and}\qquad Z(K)\le\min\{12,n-4\}.
\end{equation}
If $m=1$, then $k=7$ and $t_H=\eta=0$. The sole vertex $v$ of $K$ has degree seven in $G$, so $\tau(v)$ is odd by~\eqref{eq:kite}. But every true $3$-face at $v$ lies in $H$, contrary to $t_H=0$. Thus, $m\ge2$. Let $r$ be the number of components of $K$ and $\ell$ the total length of their outer walks. Let $q_K$ count the vertices of $K$ with clean neighbors in both $K$ and $W$.

\Needspace{7\baselineskip}
\begin{claim}\label{cl:disk-bounds}
The graph $K$ satisfies
\begin{equation}\label{eq:peelC}
 2m-q_K-\ell\ge4(r-1)+8-k,
\end{equation}
with equality only if $h_H=\eta=\rho_H=0$.
\end{claim}
\begin{claimproof}
We first bound $a_2+2t_H+t_K$. This sum counts each bounded $3$-face of $H$ twice, and a third time if it lies in $K$. At each vertex of $K$, count incidences with true $3$-faces and pairs of edges to $W$ that are consecutive in $\mathscr{S}(D)$. There are at most $m+2h_K$ incidences by~\eqref{eq:kite}. All $b_K$ clean edges leaving $K$ end in $W$. A vertex incident with $d>0$ such edges gives at most $d$ pairs in cyclic order, and at most $d-1$ if it has a neighbor in $K$. Hence there are at most $b_K-q_K$ pairs. A bounded $3$-face of $H$ meeting $K$ in $i\ge1$ vertices gives $i$ incidences and, if $i=1$, one pair. Since every vertex of $K$ has clean degree at least four, each pair determines a unique face.

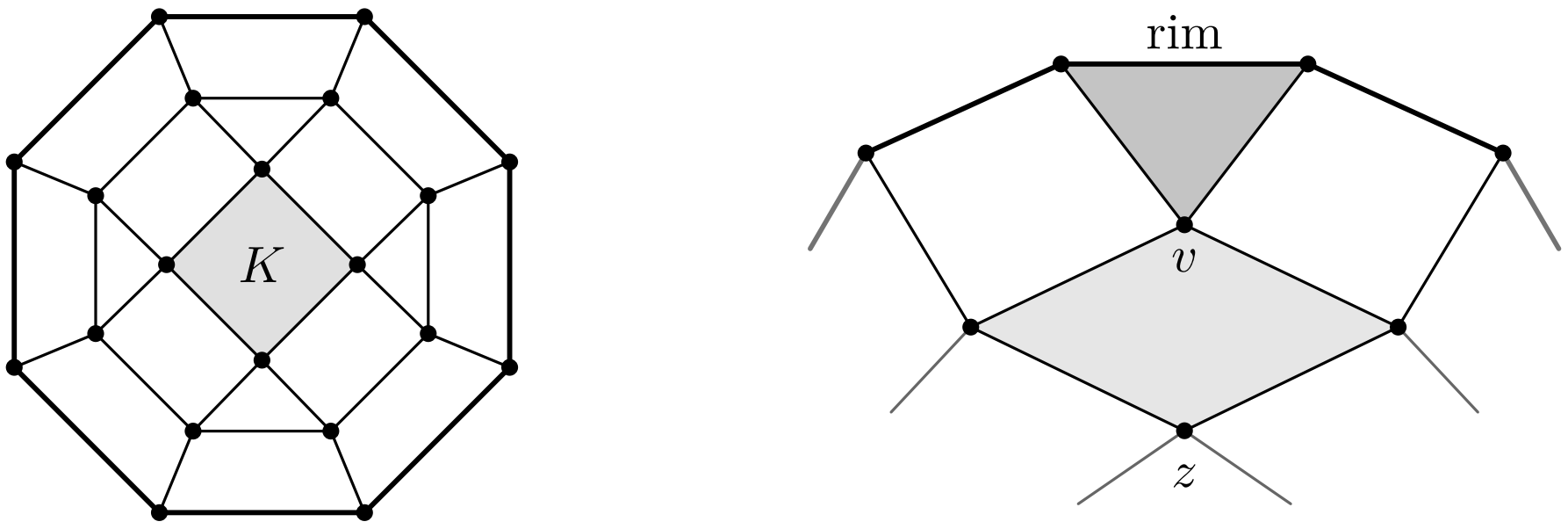
\begin{figure}[!t]
\centering
\begin{tikzpicture}[semithick,line join=round,line cap=round,
                    every node/.style={font=\small,inner sep=2pt}]
  % A disk with twelve interior vertices and an octagonal rim.
  \begin{scope}[xshift=-3.5cm]
    \foreach \i in {0,...,7}{
      \coordinate (r\i) at ({45*\i-22.5}:2.02);
      \coordinate (w\i) at ({45*\i-22.5}:1.356);
    }
    \foreach \i in {0,...,3} \coordinate (k\i) at ({90*\i}:.719);
    \fill[black!12] (k0)--(k1)--(k2)--(k3)--cycle;
    \draw[line width=1.1pt] (r0)--(r1)--(r2)--(r3)--(r4)--(r5)--(r6)--(r7)--cycle;
    \draw (w0)--(w1)--(w2)--(w3)--(w4)--(w5)--(w6)--(w7)--cycle
          (k0)--(k1)--(k2)--(k3)--cycle;
    \foreach \i in {0,...,7} \draw (r\i)--(w\i);
    \foreach \i/\j/\k in {0/0/1,1/2/3,2/4/5,3/6/7}
      \draw (w\j)--(k\i)--(w\k);
    \foreach \i in {0,...,7} \fill (r\i) circle (1.8pt) (w\i) circle (1.8pt);
    \foreach \i in {0,...,3} \fill (k\i) circle (1.8pt);
    \node at (0,0) {$K$};
  \end{scope}
  % A separate local example around a vertex of W.
  \begin{scope}[xshift=3.45cm]
    \coordinate (v) at (0,.3);
    \coordinate (l) at (-1.61,-.47);
    \coordinate (r) at (1.61,-.47);
    \coordinate (z) at (0,-1.25);
    \coordinate (p) at (-.93,1.51);
    \coordinate (q) at (.93,1.51);
    \coordinate (s) at (-2.4,.84);
    \coordinate (t) at (2.4,.84);
    \fill[black!23] (p)--(v)--(q)--cycle;
    \fill[black!10] (l)--(v)--(r)--(z)--cycle;
    \draw[line width=1.1pt] (s)--(p)--(q)--(t);
    \draw[black!55,line width=1.05pt] (s)--(-2.82,.12) (t)--(2.82,.12);
    \draw[black!60] (l)--(-2.21,-1.11) (r)--(2.21,-1.11)
                    (z)--(-.8,-1.8) (z)--(.8,-1.8);
    \draw (s)--(l)--(z)--(r)--(t) (l)--(v)--(r) (p)--(v)--(q);
    \foreach \j in {v,l,r,z,p,q,s,t} \fill (\j) circle (1.8pt);
    \node[above=1pt] at (0,1.51) {rim};
    \node[below=3pt] at (v) {$v$};
    \node[below=5pt] at (z) {$z$};
  \end{scope}
\end{tikzpicture}
\caption{The layers for $k=8$ (left) and the consecutive edges at $z\in V(K)$ (right).}\label{fig:layers}
\end{figure}

For each triangle counted by $a_2$, let $v\in W$ be the vertex off the rim. These vertices are distinct, since each has only two clean neighbors on the rim and each rim edge bounds only one face in $\Delta$. At most $h_H-h_K$ of these vertices have $d_0(v)\ge5$. If $d_0(v)=4$, then $\tau(v)=1$ by~\eqref{eq:kite}. The two remaining clean edges at $v$ are consecutive and bound a $4$-face at $v$. Both lie on the outer walk of $H$, since the sector containing the edges to the rim lies in the outer face of $H$. Let $z$ be the vertex opposite $v$ on this $4$-face. If $z$ lies on the rim, both sectors at $v$ in $H$ belong to the outer face, so $v$ contributes one to $\rho_H$. If $z\in V(K)$, the two sides at $z$ form a consecutive pair to $W$ (Figure~\ref{fig:layers}, right). This pair determines the $4$-face and hence $v$. No triangle uses it.

The $4$-faces with $z\in W$ and the bounded $3$-faces of $H$ disjoint from $K$ are bounded faces of $H[W]$ containing no vertex of $K$. Since $K$ is nonempty, at most $g_H$ of the $g_H+1$ bounded faces have this property. Each triangle contributes two to the sum and each $4$-face accounts for at most four choices of $v$. Adding these bounds and using $b_K+h_K=\Psi(K)$, we obtain
\[
 a_2+2t_H+t_K\le m+h_H+\Psi(K)-q_K+\rho_H+4g_H.
\]

The first face count in $\Delta$ and
\[
 \Psi(H)=4+\ell_H-t_H+2h_H
\]
give
\[
 a_2+2t_H=8+n-m+\rho_H-k+2h_H-a_1.
\]
Summing over the components of $K$, we have $Z(K)=4r+\ell+t_K$, whence
\[
 t_K=4r+\ell+2h_K-\Psi(K).
\]
Substituting these expressions and using $n=P-k$ and~\eqref{eq:peelB}, we obtain
\[
\begin{aligned}
 2m-q_K-\ell &\ge 4r+P+8-2k+h_H+2h_K-a_1-4g_H-2\Psi(K)\\
             &=4(r-1)+8-k+(28-P-k)+h_H+2h_K+2\eta-a_1+4\rho_H.
\end{aligned}
\]
Since $P+k\le28$ and $2\eta-a_1\ge\eta\ge0$, this proves~\eqref{eq:peelC}. Equality in~\eqref{eq:peelC} requires $h_H=\eta=\rho_H=0$.
\end{claimproof}

\Needspace{5\baselineskip}
\begin{claim}\label{cl:disk-K}
The graph $K$ is connected and has an interior vertex.
\end{claim}
\begin{claimproof}
Suppose $r\ge2$. Then $2m-q_K-\ell\ge5$ by~\eqref{eq:peelC}. By Lemma~\ref{md-innercut}, $\Psi(A)\ge4$ for each component $A$ of $K$, since $\mathscr{S}(D)\setminus V(A)$ is connected. As $\Psi(K)\le10$ by~\eqref{eq:peelB}, we have $r=2$ and $\Psi(A)\le6$ for both components. Thus, each has at most three vertices. An isolated vertex contributes two to $2m-q_K-\ell$. In a nontrivial component $A$, every vertex has one or two neighbors in $K$ and clean degree at least four, so all count toward $q_K$. Hence $A$ contributes $|V(A)|-\ell_A\le0$. Thus, $2m-q_K-\ell\le4$, a contradiction.

Suppose now that the outer walk of $K$ visits every vertex. At most $\ell-m$ vertices occur more than once. Since $K$ is connected and $m\ge2$, exactly $m-q_K$ vertices have no clean neighbor in $W$. At least
\[
 m-q_K-(\ell-m)=2m-q_K-\ell
\]
of these occur just once. By~\eqref{eq:peelC}, there are at least $8-k\ge1$ such vertices. Choose such a vertex $v$. Then $\deg_K(v)=d_0(v)\ge4$. Deleting $v$ from the outer walk leaves a walk through all other vertices, so $K\setminus\{v\}$ is connected. Consequently,
\[
 |E(K)|\ge(m-2)+4=m+2.
\]
Eliminating $t_K$ from
\[
 Z(K)=4+\ell+t_K=4m-2|E(K)|+2t_K
\]
gives
\[
 Z(K)=8+2(\ell-m)+2(|E(K)|-m)\le12
\]
by~\eqref{eq:peelB}. The bounds $\ell\ge m$ and $|E(K)|\ge m+2$ force equality. Thus, $\ell=m$, \mbox{$|E(K)|=m+2$} and $Z(K)=12$. The outer walk is a cycle with exactly two chords. By~\eqref{eq:peelB}, $n\ge16$, so $k\le6$. Now~\eqref{eq:peelC} gives $m-q_K\ge8-k\ge2$. Two vertices therefore have degree at least four in $K$. Both chords must join them, contrary to simplicity.
\end{claimproof}

We finish by deleting the outer vertices of $K$. By Claim~\ref{cl:disk-K}, $K^\circ$ is nonempty. Since $|V(K^\circ)|\le14$ and $\mathscr{S}(D)\setminus V(K^\circ)$ is connected,~\eqref{eq:peelB},~\eqref{eq:boundary} and Lemma~\ref{md-innercut} yield
\[
 12\ge Z(K)=8+2(\rho_K+g_K)+\Psi(K^\circ)\ge12.
\]
Thus, $\Psi(K^\circ)=4$ and $\rho_K=g_K=0$. By Lemma~\ref{md-innercut}, $K^\circ$ consists of a single vertex $v$. Since $\rho_K=g_K=0$, the outer walk of $K$ is a chordless cycle in $K$. Each vertex on the cycle has at most three neighbors in $K$ and hence a clean neighbor in $W$. All neighbors of $v$ in $G$ lie on this clean cycle. Consequently, $q_K=\ell=m-1$. Again $Z(K)=12$ gives $k\le6$, so~\eqref{eq:peelC} yields
\[
 2=2m-q_K-\ell\ge8-k\ge2.
\]
It follows that $k=6$ and $n=16$. Equality in~\eqref{eq:peelC} forces $h_H=\eta=\rho_H=0$, so $m=t_H+2$. Since $3t_H\le n+2h_H=16$, we have
\[
 \deg_G(v)\le m-1=t_H+1\le6,\qquad\text{a contradiction.}\qedhere
\]
\end{proof}

For simple $1$-planar graphs of order at least three, the lower bound of $24$ vertices in Lemma~\ref{lem:min-order} still holds if we drop the degree condition at the endvertices of one edge.
\Needspace{5\baselineskip}
\begin{Lemma}\label{lem:marks}
Let $G$ be a simple $1$-planar graph of order $n\ge3$, and let $ab\in E(G)$. If $\deg_G(v)\ge7$ for every $v\in V(G)\setminus\{a,b\}$, then $n\ge24$.
\end{Lemma}
\begin{proof}
Choose a counterexample $G$ of minimum order $n$. A vertex other than $a$ and $b$ has at least seven neighbors, so $8\le n\le23$. The graph $G$ is connected. Otherwise, a component disjoint from $ab$ would have minimum degree at least seven and hence at least $24$ vertices by Lemma~\ref{lem:credit} with $r=\beta=0$.

We next show that $G$ has a simple supergraph on the same vertex set with a triangulated $1$-planar drawing. Starting with any $1$-planar drawing of $G$, redraw a crossed edge as a clean edge whenever possible, keeping all other edges fixed. Each step removes one crossing. When no such redrawing is possible, add clean edges as in the proof of Lemma~\ref{lem:credit}. Let $D$ be the resulting triangulated drawing of a multigraph $H$. Suppose $H$ has two parallel edges joining $u$ and $v$. At least one was added since $G$ is simple. Both are clean, for otherwise the crossed edge could have been redrawn along the curve later used for the added edge. The two edges form a simple closed curve. Each side contains a vertex since every incident face of $\mathscr{S}(D)$ has at least three distinct boundary vertices. As $ab$ cannot cross the curve, one open side contains neither $a$ nor $b$. Let $X$ be the set of vertices on that side. Every vertex of $X$ retains all its neighbors in $G[X\cup\{u,v\}]$ since no edge crosses the curve. Add $uv$ along the curve if it is absent. As both sides contain vertices, this gives a smaller counterexample with $uv$ in place of $ab$. Hence $H$ is simple.

Finally, we apply Lemma~\ref{lem:disk} to the link of a deficient vertex. Since $n<24$, Lemma~\ref{lem:credit} with $r=0$ forces a deficient vertex in $H$. Only $a$ and $b$ can be deficient, so we may assume that $k=\deg_H(a)\le6$. The clean cycle $L_H(a)$ has length $k$ and contains $b$. The disk bounded by $L_H(a)$ and not containing $a$ has $n-1-k\ge1$ interior vertices, all of degree at least seven. A single interior vertex could have at most $k\le6$ neighbors, all on $L_H(a)$. Thus, the disk has at least two interior vertices and $n-1\le22$ vertices in total. Lemma~\ref{lem:disk} gives $k\ge7$, a contradiction.
\end{proof}

\Needspace{16\baselineskip}
%%%%%%%%%%%%%%%%%%%%%%%%%%%%%%%%%%%%%%%%%%%%%%%%%%%%%%%%%%%%%%%%%%%%%%%%%%%%%%%%%%%%
\section{Proof of Theorem~\ref*{thm:main}}\label{sec:main-proof}\label{sec:separate}
%%%%%%%%%%%%%%%%%%%%%%%%%%%%%%%%%%%%%%%%%%%%%%%%%%%%%%%%%%%%%%%%%%%%%%%%%%%%%%%%%%%%
 In this section, we prove Theorem~\ref{thm:main}. We begin with an outline of the proof.
 Let $G$ be a simple $1$-planar graph of order $n\ge92$ and minimum degree $7$. We apply the Tutte--Berge theorem, using Lemma~\ref{lem:min-order} when no vertices are deleted. For nonempty $S\subseteq V(G)$, we assign weight $23-c$ to each odd component of $G\setminus S$ of order $c<23$. It suffices to bound the total weight by $24(|S|-1)$. Counting selected edges to $S$ at both endvertices gives each such component a score. Claims~\ref{cl:parts} and~\ref{cl:budget} yield the bound unless a component's score is less than its weight. We can then separate two vertices of $S$ by deleting that component and at most two further edges from an auxiliary graph (Claim~\ref{cl:separate}). Counting separately in the resulting components offsets the loss from these deletions.

\Needspace{7\baselineskip}
\begin{proof}[Proof of Theorem~\ref{thm:main}]
Let $M$ be a maximum matching of $G$. For each $S\subseteq V(G)$, write $s=|S|$ and $q=\odd(G\setminus S)$. By Lemma~\ref{lem:tb}, $2|M|$ is the minimum of $n+s-q$ over all such $S$. Hence $|M|\ge\frac{11n+12}{23}$ if and only if
\[
 n-23(q-s)\ge24\qquad\text{for every }S\subseteq V(G).
\]
Suppose first that $S=\emptyset$. Each component of $G$ has minimum degree at least seven by hypothesis and at most seven by the edge bound in Section~\ref{sec:intro}. By Lemma~\ref{lem:min-order}, each odd component has at least $29$ vertices, so $n\ge29q$. If $q\ge4$, then $n-23q\ge6q\ge24$. If $q\le3$, then $n\ge92$ gives $n-23q\ge92-23\cdot3=23$. Since $n$ and $q$ have the same parity, $n-23q$ is even and hence at least $24$.

Now fix a nonempty set $S\subseteq V(G)$. Let $F$ consist of the odd components of $G\setminus S$ of order less than~$23$, the vertices of $S$ and all edges joining $S$ to these components. For each component $C$ of $F\setminus S$, let $c=|V(C)|$ and assign to $C$ the \emph{weight} $w(C)=23-c$. Each such component satisfies $c+w(C)=23$, and every other odd component of $G\setminus S$ has at least $23$ vertices. Hence $n-s+\sum_C w(C)\ge23q$, or equivalently,
\begin{equation}\label{eq:GE}
 n-23(q-s)\ge24s-\sum_C w(C).
\end{equation}
It therefore suffices to prove
\begin{equation}\label{eq:weight}
 \sum_C w(C)\le24(s-1).
\end{equation}

As in Lemma~\ref{lem:credit}, we call the vertices in $S$ \emph{roots} and the other vertices of $F$ \emph{ordinary vertices}. Each $v\in V(C)$ has all its neighbors in $V(C)\cup S$, so $\deg_F(v)=\deg_G(v)\ge7$. For each such $v$, we retain exactly $(7-\deg_C(v))_+$ of the edges joining $v$ to $S$ and delete the rest. Let $F'$ be the resulting graph. Then $F'\setminus S=F\setminus S$. We call the retained edges to $S$ \emph{root edges}. A root is \emph{incident with} $C$ if a root edge joins it to $C$. In $F'$, each ordinary vertex has degree at least seven, with equality whenever it is incident with a root edge. Fix a $1$-planar drawing $D_0$ of $F'$.

\Needspace{16\baselineskip}
We count the root edges between a set $Y$ of ordinary vertices and $S$ in two ways. For $v\in V(F')$ and $X\subseteq V(F')$, let $d_X(v)$ denote the number of remaining root edges from $v$ to $X$. Each vertex $v\in Y$ contributes $g(d_S(v))$, where
\[
 g(j)=
 \begin{cases}
 0 & \text{if }0\le j\le2,\\
 1 & \text{if }j=3,\\
 2j-4 & \text{if }j\ge4.
 \end{cases}
\]
For $j\ge3$, we obtain $g(j)$ by multiplying the coefficient of $|T_j|$ in Lemma~\ref{lem:independent} by $\frac23$ and rounding down. At each root, we count at most two edges to $Y$, as in Lemma~\ref{lem:plane}. This gives the two counts
\[
 I(Y)=\sum_{v\in Y}g(d_S(v))\qquad\text{and}\qquad
 h(Y)=\sum_{x\in S}\min\{2,d_Y(x)\}.
\]
We define the \emph{score} of $Y$ by
\[
 \sigma(Y)=I(Y)+4\bigl(h(Y)-4\bigr)_+.
\]
For $Y=V(C)$, we write $I(C)$, $h(C)$ and $\sigma(C)$. In proving Claim~\ref{cl:budget}, we bound the sums of the two terms of $\sigma(Y)$ separately over disjoint sets $Y$ satisfying~\eqref{eq:parts}.

Call $C$ \emph{light} if $\sigma(C)<w(C)$ initially, when all root edges are present. If $c=1$, the seven root edges of $C$ have distinct roots. Thus, $I(C)=g(7)=10$ and $h(C)=7$, so
\[
 \sigma(C)=10+4(7-4)=22=w(C).
\]
Since $c$ is odd, every light component has at least three vertices.

For each component $C$ that is not light, start with the partition $\mathcal P=\{V(C)\}$. If a part $Y$ violates~\eqref{eq:parts}, split it into $r\ge2$ nonempty sets with fewer than $2(r-1)$ edges of $C[Y]$ joining distinct sets. Each split increases $|\mathcal P|$ by $r-1$ and $e_C(\mathcal P)$ by the number of edges between the new parts. Thus, the integer $2|\mathcal P|-e_C(\mathcal P)$ starts at $2$ and increases by at least one at each split. After at most $c-1$ splits, we obtain a partition $\mathcal P_C$ in which every part satisfies~\eqref{eq:parts}. It follows that $e_C(\mathcal P_C)\le2|\mathcal P_C|-3$ whenever $|\mathcal P_C|>1$.

\Needspace{4\baselineskip}
\begin{claim}\label{cl:parts}
Let $C$ be a component of $F'\setminus S$ that is not light. Then the initial scores of the parts in $\mathcal P_C$ sum to at least $w(C)$.
\end{claim}
\begin{claimproof}
If $\mathcal P_C=\{V(C)\}$, the claim follows from $\sigma(C)\ge w(C)$. Assume now that $|\mathcal P_C|\ge2$. We prove that the sum is at least $24-c=w(C)+1$.

For each part $Y\in\mathcal P_C$, let $j=|Y|$ and $u=|E_C(Y,V(C)\setminus Y)|$. Since $Y\ne V(C)$ and $C$ is connected, $u\ge1$. We show that $j+\sigma(Y)+4u\ge16$.

Suppose first that $Y=\{v\}$, so $\deg_C(v)=u$. We may assume that $u\le3$, since otherwise $4u\ge16$. The $7-u$ root edges at $v$ have distinct endvertices in $S$, so $h(Y)=7-u$ and $I(Y)=g(7-u)\ge4$. Hence $\sigma(Y)\ge4+4(3-u)=16-4u$.

Suppose now that $j\ge2$. The vertex sets of the components of $C[Y]$ form a partition of $Y$ with no edges between parts. By~\eqref{eq:parts}, this partition has only one part, so $C[Y]$ is connected. For the partition into singletons, the same condition gives $2(j-1)\le|E(C[Y])|$. Since $C[Y]$ is simple, $|E(C[Y])|\le\binom j2$, so $j\ge4$.

Let $R=\{x\in S:d_Y(x)>0\}$ and $H=F'[Y\cup R]$. Then $H$ is a simple $1$-planar graph with $H\setminus R=C[Y]$. The set $R$ is independent, and $\deg_H(x)=d_Y(x)>0$ for each $x\in R$. Each $v\in Y$ has degree at least seven in $F'$ and retains all its root edges in $H$. Its deficit in $H$ is at most the number of its neighbors in $V(C)\setminus Y$, so the total deficit is at most $u$. Since $\min\{2d,5\}\le\frac52\min\{2,d\}$ for $d\ge1$, the sum over the roots in~\eqref{eq:credit} is at most $\frac52h(Y)$. Applying Lemma~\ref{lem:credit} to $H$ and using the definition of $\sigma(Y)$, we obtain
\[
 24\le j+2u+\frac52h(Y)\le j+2u+10+4(h(Y)-4)_+\le j+2u+10+\sigma(Y).
\]
Since $u\ge1$, this gives $j+\sigma(Y)+4u\ge16$ in this case as well.
Summing over all $Y\in\mathcal P_C$, we count each vertex of $C$ once and each edge between parts twice.
Using $e_C(\mathcal P_C)\le2|\mathcal P_C|-3$, we obtain
\[
 \sum_{Y\in\mathcal P_C}\sigma(Y)\ge16|\mathcal P_C|-8e_C(\mathcal P_C)-c
 \ge24-c=w(C)+1.\qedhere
\]
\end{claimproof}

We next bound the total score in terms of the number of roots. The bound holds for any subset of the root edges, with scores recomputed accordingly.

\Needspace{7\baselineskip}
\begin{claim}\label{cl:budget}
Let $B\subseteq S$ with $b=|B|\ge2$. Let $\mathcal Y$ be a family of disjoint nonempty subsets of $V(F')\setminus S$, each satisfying~\eqref{eq:parts}. Write $U=\bigcup_{Y\in\mathcal Y}Y$. If every remaining root edge with one endvertex in $U$ has its other endvertex in $B$, then
\begin{equation}\label{eq:budgets}
 \sum_{Y\in\mathcal Y}\sigma(Y)\le24(b-2).
\end{equation}
\end{claim}
\begin{claimproof}
Let $T=\{v\in U:d_S(v)\ge3\}$. Only vertices in $T$ contribute to $\sum_{Y\in\mathcal Y}I(Y)$, each exactly once since the sets in $\mathcal Y$ are disjoint. If $T=\emptyset$, this sum is zero.
Otherwise, let $H$ be the bipartite subgraph of $F'$ on $B\cup T$ formed by the remaining root edges at $T$. Then $H$ is simple and $1$-planar, and $\deg_H(v)=d_S(v)\ge3$ for every $v\in T$. Applying Lemma~\ref{lem:independent} to the independent set $T$ and using the definition of $g$, we obtain
\[
 \sum_{Y\in\mathcal Y}I(Y)=\sum_{v\in T}g(d_S(v))\le\frac23(12b-24)=8(b-2).
\]

Let $Y_1,\ldots,Y_z$ be the sets $Y\in\mathcal Y$ with $h(Y)>4$. If $z=0$, all the terms $(h(Y)-4)_+$ vanish. Otherwise, for each $x\in B$ and each $i$, choose $\min\{2,d_{Y_i}(x)\}$ remaining root edges from $x$ to $Y_i$. This gives $h(Y_i)$ edges at $Y_i$.
By Lemma~\ref{lem:plane}, $D_0$ contains a plane subgraph consisting of a spanning tree of each $F'[Y_i]$ and at least half the chosen edges in total. Keep all roots in $B$, including isolated ones, and contract each tree.
The resulting plane graph $Q$ is bipartite with $b+z$ vertices. By Lemma~\ref{lem:plane}\textup{(iii)}, no two edges join the same root to the same contracted vertex, so $Q$ is simple. Since $b+z\ge3$, Lemma~\ref{lem:bipartite-plane} yields
\[
 \frac12\sum_{i=1}^z h(Y_i)\le |E(Q)|\le2(b+z)-4.
\]
Multiplying by two and subtracting $4z$, we obtain
\[
 \sum_{Y\in\mathcal Y}(h(Y)-4)_+=\sum_{i=1}^z h(Y_i)-4z\le4(b-2).
\]
Since $8+4\cdot4=24$, the definition of $\sigma(Y)$ now gives~\eqref{eq:budgets}.
\end{claimproof}

We shall use the weaker bound $24(b-1)$ in~\eqref{eq:budgets}. It also holds for $b=1$, since then $d_S(v)\le1$ for every $v\in Y$ and $h(Y)\le2$, so $\sigma(Y)=0$. If no component is light, this bound with $B=S$ and Claim~\ref{cl:parts} give~\eqref{eq:weight}. To handle light components, we separate roots and apply the bound in each component meeting $S$. With the number of roots unchanged, each additional such component reduces the total bound by $24$.

Let $C$ be a light component of $F'\setminus S$ with all its root edges present. Let $S_C$ be the set of roots incident with $C$ and $k=|S_C|$. Recall that $3\le c\le21$. If $k\le1$, then $F'[V(C)\cup S_C]$ has at most $22$ vertices and only a root can be deficient. Applying Lemma~\ref{lem:marks} to an edge at that root, or to any edge of $C$ if $k=0$, gives a contradiction. Thus, $k\ge2$. In Claim~\ref{cl:separate} we separate two roots of $S_C$ in $L=F'\setminus V(C)$ by deleting at most two edges.

To study $C$, let $J$ be the subgraph of $F'$ induced by $V(C)$ and the roots with at least three neighbors in $C$. Let $D_J=D_0|_J$. Let $m$ be the number of roots in $J$, so $n_J=|V(J)|=c+m$. Each retained root contributes two to $h(C)$, and each omitted root contributes its number of neighbors in $C$. Thus, $\beta=h(C)-2m$ counts the omitted root edges at $C$. Their endvertices in $C$ are called \emph{targets}. Each target has degree seven in $F'$, so its deficit in $J$ equals the number of omitted edges at that vertex. Hence $\beta$ is the total deficit on $V(C)$ in $J$.
\Needspace{6\baselineskip}
\begin{claim}\label{cl:order}
Every light component $C$ of $F'\setminus S$ satisfies $|V(C)|\ge9$ and $\delta(C)\ge4$.
\end{claim}
\begin{claimproof}
By the definition of a light component,
\[
 c+I(C)+4(h(C)-4)\le c+\sigma(C)<c+w(C)=23.
\]
Adding $16$ and noting that $I(C)\ge0$ and $c+4h(C)$ is odd, we obtain
\begin{equation}\label{eq:manual-h}
 c+4h(C)+I(C)<39\qquad\text{and}\qquad c+4h(C)\le37.
\end{equation}
If $m>0$, Lemma~\ref{lem:credit} applied to $J$ gives $c+2\beta+5m\ge25$. If $m=0$, then $c+2\beta\ge24$ by~\eqref{eq:credit}, so $c+2\beta\ge25$ since $c$ is odd. The $m$ roots in $J$ contribute two each to $h(C)$, and the other $k-m$ roots in $S_C$ contribute at least one each. Since $\beta=h(C)-2m$, we have
\begin{equation}\label{eq:spoke-count}
 25\le c+2\beta+5m=c+2h(C)+m\qquad\text{and}\qquad k+m\le h(C).
\end{equation}
We first show that $c+I(C)\ge7$. This holds if $c\ge7$. If $c\in\{3,5\}$, then each $v\in V(C)$ has at least $7-(c-1)=8-c$ root edges. Hence $I(C)\ge c\,g(8-c)\ge7-c$. By~\eqref{eq:manual-h}, $4h(C)<32$, so $h(C)\le7$. Since $2m\le h(C)$, we have $m\le3$. Now~\eqref{eq:spoke-count} gives $c\ge25-2h(C)-m\ge8$. Since $c$ is odd, $c\ge9$.

Suppose now that $\deg_C(v)\le3$ for some $v\in V(C)$. Then $d_S(v)\ge4$, so $v$ has at least four distinct neighbors in $S$. Hence $k\ge4$ and $I(C)\ge g(4)=4$. It follows from~\eqref{eq:manual-h} that $c+4h(C)<35$, so $c+4h(C)\le33$ by parity. By~\eqref{eq:spoke-count}, we also have $c+2h(C)+m\ge25$ and $h(C)\ge k+m$. Therefore,
\[
 8=33-25\ge2h(C)-m\ge2(k+m)-m=2k+m\ge8.
\]
Equality holds throughout, so $m=0$ and $h(C)=k=4$. Each of the four roots in $S_C$ has exactly one neighbor in $C$, namely $v$. Thus $\deg_C(u)\ge7$ for all $u\in V(C)\setminus\{v\}$. Applying Lemma~\ref{lem:marks} to an edge of $C$ incident with $v$ gives $c\ge24$, contrary to $c\le21$.
\end{claimproof}

The next claim allows us to triangulate $D_J$ without parallel edges.
\Needspace{5\baselineskip}
\begin{claim}\label{cl:connected}
For each light component $C$ of $F'\setminus S$, the graph $J$ is $3$-connected.
\end{claim}
\begin{claimproof}
We first prove the following bounds. The case $n_J\le18$ will be used in Claim~\ref{cl:large}.
\begin{equation}\label{eq:range}
 c+2\beta+5m=c+2h(C)+m\le
 \begin{cases}
 28 & \text{if } n_J\le18,\\
 31 & \text{if } n_J>18.
 \end{cases}
\end{equation}
Since $\beta=h(C)-2m$, the average of $c+4h(C)$ and $c+2m$ is $c+2\beta+5m$. By~\eqref{eq:manual-h}, $c+4h(C)\le37$. Together with $2m\le h(C)$ and $c\le21$, this gives
\[
 c+2m\le c+h(C)\le\frac{3c+37}{4}\le25.
\]
Suppose that $n_J\le18$. If $m\le2$, then $c+2m=n_J+m\le20$, so $c+2m\le19$ by parity. If $m\ge3$, then $h(C)\ge2m$ and~\eqref{eq:manual-h} give
\[
 c+2m\le c+4h(C)-6m\le37-6m\le19.
\]
Averaging $37$ with $19$ for $n_J\le18$ and with $25$ for $n_J>18$ gives~\eqref{eq:range}.

Suppose now that $J$ is not $3$-connected. Since $n_J\ge c\ge9$, $J$ has a vertex cut $X$ with $|X|\le2$. Each root contributes five to $c+2\beta+5m$, and each $v\in V(C)$ contributes $1+2{(7-\deg_J(v))}_+$. Let $Q$ be a component of $J\setminus X$. Since each root in $J$ has at least three neighbors in $C$ and $|X|\le2$, $Q$ contains an ordinary vertex. Let $A$ be a component of the graph obtained from $Q$ by deleting its roots. Each vertex of $A$ retains all its neighbors in $C$ outside $X$. By Claim~\ref{cl:order}, $\delta(A)\ge\delta(C)-|X|\ge2$, so $|V(A)|\ge3$. Let $R$ be the set of vertices in $V(J)\setminus V(A)$ with a neighbor in $A$. Obtain $H$ from $J[V(A)\cup R]$ by deleting all edges within $R$. Since $J$ is connected, $R\ne\emptyset$. In $H$, $R$ is independent and each of its vertices has positive degree. For each $v\in V(A)$, $\deg_H(v)=\deg_J(v)$, so its deficit is unchanged. By Lemma~\ref{lem:credit} applied to $H$ with root set $R$, the vertices of $A$ contribute at least $25-5|R|$. Each vertex of $R\setminus X$ lies in $Q$ and is a root by the choice of $A$. These roots contribute $5|R\setminus X|$, so $Q$ contributes at least $25-5|R\cap X|\ge25-5|X|$. Since $J\setminus X$ has at least two components and each vertex of $X$ contributes at least one, we have
\[
 c+2\beta+5m\ge2(25-5|X|)+|X|=50-9|X|\ge32,
\]
contrary to~\eqref{eq:range}.
\end{claimproof}

Claim~\ref{cl:connected} has two consequences for $D_J$. First, $D_J^\times$ has no cut vertex. Deleting an original vertex leaves $J$ connected, and each crossing on a deleted edge still lies on the other edge. Deleting a crossing vertex amounts to deleting two edges of $J$, which is $3$-edge-connected. Adding clean edges cannot create a cut vertex. Second, triangulating $D_J$ as in the proof of Lemma~\ref{lem:marks} yields a simple drawing. Any two parallel edges would be clean and would separate two vertices of $J$. Their common endvertices would form a vertex cut of size two, a contradiction. An \emph{external path} is a path in $L$ between distinct roots of $S_C$. By $1$-planarity, any edge of $J$ crossed by an external path or an omitted root edge is clean in $D_J$. An external path can change chambers only at a retained root, since $V(J)\cap V(L)$ consists of the retained roots.

\Needspace{6\baselineskip}
\begin{claim}\label{cl:large}\emergencystretch=1.5em
Suppose that all roots in $S_C$ lie in the same component of $L$. Then \mbox{$19\le n_J\le23$}, and exactly one of the following cases occurs.
\begin{enumerate}[label=\textup{(\roman*)},leftmargin=*,nosep,itemsep=2pt]
\item $m=1$, $c\ge19$ and $1\le\beta\le2$.
\item $m=2$, $c\ge17$ and $\beta\le1$.
\end{enumerate}
\end{claim}
\begin{claimproof}
We first prove that $m\ge1$ and $n_J\ge19$. Suppose instead that $m=0$ or $n_J\le18$.
If $m=0$, every external path avoids $V(J)$, so all roots in $S_C$ lie in one chamber of $D_J$. Each target touches this chamber, since an omitted root edge joins it to a root in $S_C$.
If $m>0$, consecutive retained roots on any external path touch a common chamber. For each target $y$, choose an omitted root edge $xy$ and an external path from $x$ to a retained root. Then $y$ and the first retained root on this path touch a common chamber.
Triangulate $D_J$ as in the proof of Lemma~\ref{lem:marks}. By the argument following Claim~\ref{cl:connected}, the resulting drawing is simple. These incidences persist, since removing crossings can only merge chambers and adding clean edges leaves them unchanged.

We select $p$ chambers so that each retained root and each target touches at least one of them. We require the incidence graph of the retained roots and selected chambers to be connected. Each root is adjacent to the selected chambers it touches.
If $m=0$, take the common chamber, so $p=1$.
For $m>0$, form an auxiliary graph on the retained roots by joining two roots whenever they touch a common chamber. The external paths show that this graph is connected. For each edge of a spanning tree, select a chamber touched by both endvertices.
For each target still uncovered, select a chamber it shares with a retained root. There are at most $\beta$ targets, so $p\le m-1+\beta$ for $m>0$. In all cases $p\ge1$, since $k\ge2$ guarantees a target when $m=1$.

Let $a$ be the number of cubic roots in the triangulated drawing. We delete these roots. Each already had at least three neighbors in $C$, so all its neighbors are ordinary.
As in the proof of Lemma~\ref{lem:credit}, all three incident edges are clean. Thus each cubic root touches just one chamber, which must be selected. Deleting it merges its three incident true $3$-faces into one, and its neighbors still touch this chamber.
Let $D^*$ be the resulting triangulated drawing, $t$ the number of true faces in ${(D^*)}^\times$ and $d_1,\ldots,d_{m-a}$ the full degrees of the remaining roots. The total deficit on $V(C)$ is at most $\beta+3a$, since adding edges cannot increase it and each deletion increases it by at most three.
By~\eqref{eq:kite}, the degree sum satisfies
\[
 8(c+m-a)-16-t\ge7c-\beta-3a+\sum_i d_i.
\]
Rearranging gives
\begin{equation}\label{eq:triangle-debit}
 t\le c+8m-5a-16+\beta-\sum_i d_i.
\end{equation}
The incidence graph $B$ of the remaining roots and selected chambers is connected, since the deleted roots were leaves.
Each remaining root has degree $d_i\ge4$ and clean degree at least three, so at most $d_i-3$ of its edges are crossed. If none is crossed, the root touches only one chamber. Otherwise, the root touches at most one chamber per sector between consecutive crossed edges. Thus in either case it touches at most $d_i-3$ chambers.
Counting the edges of the connected graph $B$, we obtain
\[
 m-a+p-1=|V(B)|-1\le |E(B)|\le\sum_i(d_i-3).
\]
Substituting $\sum_i d_i\ge4(m-a)+p-1$ into~\eqref{eq:triangle-debit} gives
\begin{equation}\label{eq:chamber-debit}
 t\le c+4m-15+\beta-p-a.
\end{equation}

Let $U$ consist of all vertices touching a selected chamber in $D^*$. We estimate $|U|$ and $e(U)$ by traversing the selected chambers. Since $B$ is connected, we may order them so that each after the first shares a root with an earlier one.
Start at any vertex touching the first chamber. In each chamber, take a clean edge at a vertex already reached. If the chamber contains true $3$-faces, choose the edge on one of them and traverse these faces across shared sides. Otherwise, only the endvertices of this edge touch the chamber (Section~\ref{sec:notation}).
Each initial edge and each true $3$-face adds at most one vertex, so $|U|\le1+p+t$. At most $p$ vertices are added by initial edges, and each has at least one earlier clean neighbor. Each vertex added by a face has at least two. Counting each clean edge at its later endvertex gives $e(U)\ge2(|U|-1)-p$.

If $m=0$, we claim that $|U|\ge4$. Here $p=1$, and $U$ contains both endvertices of the initial edge and all deficient vertices.
If $|U|=2$, Lemma~\ref{lem:marks} applied to this edge gives $c\ge24$, contrary to $c\le21$. If $|U|=3$, the three vertices bound a true $3$-face.
The opposite disk has $c-3\ge6$ interior vertices, all of full degree at least seven. Since $c\le21$, Lemma~\ref{lem:disk} requires its boundary to have length at least eight, a contradiction.

Let $H=\mathscr{S}(D^*)\setminus U$ and $n_H=|V(H)|$. By construction, $\mathscr{S}(D^*)[U]$ is connected and $U$ contains all remaining roots, all targets and all neighbors of deleted roots.
Thus each vertex of $H$ has full degree at least seven. By the proof of Claim~\ref{cl:order}, $m\le3$ and $h(C)\le7$.
Combining $|U|\le1+p+t$ with~\eqref{eq:chamber-debit} gives
\[
 n_H=c+m-a-|U|\ge14-3m-\beta=14-m-h(C)\ge4.
\]
If $n_J\le18$, then $n_H\le17$ since $U\ne\emptyset$. For $m=0$, we have $n_H\le c-4\le17$.
Hence Lemma~\ref{md-innercut} gives $\Psi(H)\ge8$. Combining the bound on $e(U)$ with~\eqref{eq:clean-cut} and~\eqref{eq:chamber-debit}, we obtain
\[
 \Psi(H)\le t-4+2p\le c+4m-19+\beta+p-a.
\]
If $m=0$, then $p=1$ and $\beta=h(C)$. By the proof of Claim~\ref{cl:connected}, $c+h(C)\le25$, so $\Psi(H)\le c+h(C)-18\le7$, a contradiction.
Thus $m>0$ and $n_J\le18$. Using $p\le m-1+\beta$ and the first bound in~\eqref{eq:range}, we obtain
\[
 8\le\Psi(H)\le c+4m-19+\beta+p-a\le c+5m+2\beta-20-a\le8-a.
\]

Hence $a=0$ and equality holds throughout. In particular, $p=m-1+\beta$.
Equality in~\eqref{eq:chamber-debit} forces both bounds on $|E(B)|$ to be tight. Thus $B$ is a tree and each root of degree $d_i$ touches exactly $d_i-3$ selected chambers. If $d_i\ge5$, there must be $d_i-3$ sectors at the root, so it has clean degree three and every chamber it touches is selected.
The two bounds averaged in~\eqref{eq:range} must also be tight, so $c+4h(C)=37$ and $c+2m=19$. Subtracting gives $3m+2\beta=9$, since $h(C)=2m+\beta$. This leaves $(m,\beta)=(3,0)$ or $(1,3)$.

If $m=3$, then $\beta=0$ and $p=2$. The two chambers chosen for the spanning tree each touch at least two roots. Since $|E(B)|=4$, each touches exactly two.
Their common root $v$ has degree five and the other two roots have degree four. Since $d_0(v)=3$, two edges at $v$ are crossed. The two kites at $v$ therefore share a clean edge $vu$.
Only $v$ and $u$ touch the chamber along $vu$ (Section~\ref{sec:notation}). This chamber is selected, so $u$ is a root of degree four. But $u$ has two crossed edges, one in each kite, so $d_0(u)\le2$, a contradiction.

If $m=1$, then $\beta=3$, $c=17$ and $p=3$. The root $v$ touches all three chambers, so it has degree six and lies on three kites (Figure~\ref{fig:star-kites}).
Each clean edge at $v$ lies between two kites. Thus $U$ consists of $v$ and its three clean neighbors. The link of $v$ is a clean $6$-cycle containing $U\setminus\{v\}$.
The disk not containing $v$ has $18-1-6=11$ interior vertices, each of full degree at least seven, contrary to Lemma~\ref{lem:disk}.

Thus $m\ge1$ and $n_J\ge19$. Using $n_J=c+m$ and $h(C)=2m+\beta$ in~\eqref{eq:manual-h}, we obtain
\[
 19+7m+4\beta\le n_J+7m+4\beta=c+4h(C)\le37.
\]
By~\eqref{eq:spoke-count}, $\beta\ge k-m\ge2-m$. Hence $m=1$ with $1\le\beta\le2$ or $m=2$ with $\beta\le1$.
Since $c=n_J-m$ is odd, $c\ge19$ if $m=1$ and $c\ge17$ if $m=2$. Finally, $n_J\le21+2=23$.
\end{claimproof}

We now return to the original drawing $D_J$. Two distinct vertices of $J$ are \emph{close} if they lie on a common face of $D_J^\times$ or on two faces sharing a clean edge. Nonadjacent close vertices can be joined within one face or across a single clean edge.

\Needspace{6\baselineskip}
\begin{claim}\label{cl:close}
Suppose that $L$ contains three edge-disjoint paths between any two distinct roots in $S_C$. Then each target is close to at least one retained root. If $m=2$, the two retained roots are also close.
\end{claim}
\begin{claimproof}
All roots in $S_C$ lie in one component of $L$, so $m\in\{1,2\}$ by Claim~\ref{cl:large}.
Suppose that at least one conclusion fails. If $m=2$ and the retained roots are not close, choose one of them as $z$. Otherwise, choose a target $z$ that is not close to any retained root.
Call the retained roots other than $z$ the \emph{sources}. These sources and $z$ are the \emph{marked vertices}.
In $D_J^\times$, the faces incident with a source are \emph{source faces} and those incident with $z$ are \emph{destination faces}. All other faces are \emph{intermediate faces}. By the choice of $z$, no source face is a destination face or shares a clean edge with one.

We shall pair true $3$-faces across certain clean edges after triangulation.
If $z$ is a root, take three edge-disjoint external paths from the unique source to $z$.
If $z$ is a target, choose an omitted root edge $xz$. Extend three edge-disjoint external paths from a fixed source to $x$ by $xz$.
Stop each path when it first enters a destination face. Keep the segment from the last preceding exit from a source face to this entry.
Each segment thus crosses at least two clean edges. Between its first and last crossings it traverses only intermediate faces and avoids $V(J)$, since all retained roots are marked.
By $1$-planarity, two segments can cross the same edge only on their common extension $xz$, at their last crossing.

Select the first edge crossed by each segment. These edges are distinct.
If the last edges are distinct, select all three. Otherwise, select only the repeated last edge.

Let $r\in\{4,6\}$ be the number of selected edges. If $r=4$, then $xz$ crosses the repeated edge as it leaves the intermediate face $f_x$ containing $x$ and enters a destination face.
The three original paths start outside $f_x$ and end at $x$. By $1$-planarity, these edge-disjoint paths enter $f_x$ through three distinct clean sides. The edge $xz$ crosses a fourth clean side.
Each selected edge separates an intermediate face from a source or destination face. Hence neither endvertex is marked.

We triangulate $D_J$ by adding only clean edges. We keep all crossings fixed and allow parallel edges.
As noted after Claim~\ref{cl:connected}, $D_J^\times$ has no cut vertex, so every face boundary is a cycle. We need a true $3$-face on each side of every selected edge.
Both incident faces have at least three original vertices. The source or destination face contains a marked vertex besides the two unmarked endvertices. A segment enters the intermediate face through one clean side and leaves through another.
Whenever a crossing vertex lies on the boundary of a nontriangular face, join its two neighbors on the boundary to cut off a triangle. Each selected edge now borders two polygons with only original vertices.
In each source polygon form a fan centered at an incident source, and in each destination polygon form a fan centered at $z$. Triangulate the remaining polygons arbitrarily.

\begin{figure}[!t]
\centering
\begin{tikzpicture}[scale=.94,line cap=round,line join=round,>=stealth]
  \coordinate (p) at (-2.8,2.425);
  \coordinate (u) at (-1.4,0);
  \coordinate (v) at (0,2.425);
  \coordinate (w) at (1.4,0);
  \coordinate (q) at (2.8,2.425);
  \foreach \vertex/\first/\last in {u/0/120,v/180/300,w/60/180}{
    \fill[black!23] (\vertex) -- ++(\first:0.45) arc (\first:\last:0.45) -- cycle;
    \draw[thin] (\vertex) ++(\first:0.45) arc (\first:\last:0.45);
  }
  \draw (p)--(u)--(w)--(q)--(v)--cycle;
  \draw[semithick] (u)--(v)--(w);
  \foreach \vertex in {p,u,v,w,q} \fill (\vertex) circle (1.45pt);
  \node[below] at (u) {$u$};
  \node[above] at (v) {$v$};
  \node[below] at (w) {$w$};
  \node at (-1.22,0.91) {$e_1$};
  \node at (1.22,0.91) {$e_2$};
\end{tikzpicture}
\caption{The two pairs of faces at $v$ share the triangle $uvw$.}\label{fig:pairs}
\end{figure}
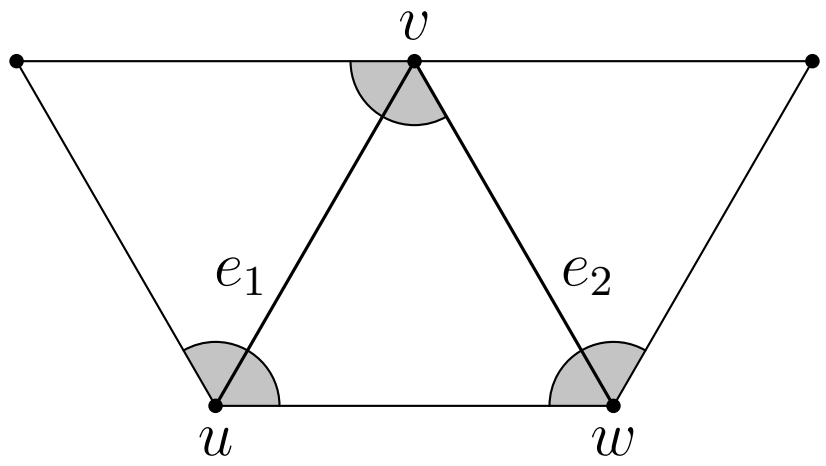

We apply~\eqref{eq:cost} to the resulting multigraph, where $\deg(v)\ge\deg_J(v)$.
As in the proof of Lemma~\ref{lem:credit}, the sum of $\lceil3\deg_J(v)/2\rceil$ is at least $11c-2\beta$ over ordinary vertices and at least $5m$ over roots.
At each endvertex of a selected edge, pair the fan triangle with the triangle on the intermediate side. This gives $2r$ candidate pairs at unmarked vertices.
The fan triangles are distinct, since only the side opposite the fan center can be selected.

No intermediate triangle has three selected sides.
Such a triangle would already be a face of $D_J^\times$, since none of its sides is new. When $r=4$, this face cannot be $f_x$, which has at least four clean sides.
Two segments can share a crossing only as they leave $f_x$ when $r=4$. Thus no side of this triangle is crossed twice. Each passage uses two sides, so the number of sides crossed is even, a contradiction.
If two selected edges share an intermediate triangle, discard one of the two pairs at their common endvertex (Figure~\ref{fig:pairs}). Each selected edge borders only one intermediate triangle, so we discard at most $r/2$ pairs.
At least $3r/2$ pairs remain, disjoint at each vertex.
When $r=4$, the polygon in $f_x$ retains at least four clean sides and has no marked vertex. Triangulating it adds a diagonal, increasing $\lceil3\deg(v)/2\rceil$ by at least one at each endvertex $v$.
Thus the unmarked vertices contribute at least $6+2=8$ extra units for $r=4$ and at least nine for $r=6$.

The marked vertices contribute at least two more units.
Since there are at most two sources, two of the three fan triangles at the first crossings have the same center and form a pair there.
We gain another unit at $z$.
If $z$ is a root, the three last edges are distinct, so any two of their fan triangles form a pair at $z$.
If $z$ is a target, let $\ell\ge1$ be the number of omitted root edges at $z$. Then $\deg(z)\ge\deg_J(z)=7-\ell$. A selected last edge gives a fan triangle at $z$, so $\tau(z)\ge1$.
Thus
\[
 2d_{\mathrm w}(z)=3\deg(z)+\tau(z)\ge22-3\ell>2(11-2\ell),
\]
and integrality gives $d_{\mathrm w}(z)\ge(11-2\ell)+1$.

Counting these $8+2=10$ extra units in~\eqref{eq:cost}, we obtain
\[
 12(c+m)-24\ge11c-2\beta+5m+10.
\]
Thus $34\le c+2\beta+7m$. By~\eqref{eq:range}, the right-hand side is at most $31+2m$, so $m=2$.
Now $c+2\beta\ge20$. Since $h(C)=4+\beta$,~\eqref{eq:manual-h} gives $c+4\beta\le21$. Thus $2\beta\le1$ and $\beta=0$.

There are no targets, so $z$ is a root and $r=6$. In~\eqref{eq:cost}, we now count at least nine pairs at unmarked vertices and two at marked vertices.
Each ordinary vertex has degree at least seven and each root has degree at least three.
These bounds sum to $7c+6$, which is odd. Since the degree sum is even, at least one bound is strict.
Hence
\[
 \sum_v\lceil3\deg(v)/2\rceil\ge11c+2\cdot5+1=11c+11.
\]
Since $m=2$,~\eqref{eq:cost} gives
\[
 12c\ge(11c+11)+11=11c+22,\qquad\text{contrary to }c\le21.\qedhere
\]
\end{claimproof}

\Needspace{6\baselineskip}
\begin{claim}\label{cl:separate}
For each light component $C$, there are two distinct roots in $S_C$ that can be separated in $L=F'\setminus V(C)$ by deleting at most two edges. If $c\le15$, no deletion is needed.
\end{claim}
\begin{claimproof}
If $S_C$ meets two components of $L$, both assertions follow. Otherwise, $c\ge17$ and $m\in\{1,2\}$ by Claim~\ref{cl:large}. This proves the second assertion.
Suppose that separating any two roots in $S_C$ requires deleting at least three edges of $L$. By Lemma~\ref{lem:edge-paths}, any two such roots are joined by three edge-disjoint external paths. Thus Claim~\ref{cl:close} applies.

Join two close vertices by a curve in a common face of $D_J^\times$ if possible and across a single clean edge otherwise. The faces in which the curve starts and ends are its \emph{initial face} and \emph{terminal face}, respectively. If the curve crosses an edge, neither endvertex lies on that edge and the terminal face does not contain the starting vertex.
If two such curves from the same vertex have distinct terminal faces, any face they share is initial for both. Thus they cross no common edge and can be drawn to meet only at that vertex.

\suppressfloats[t]
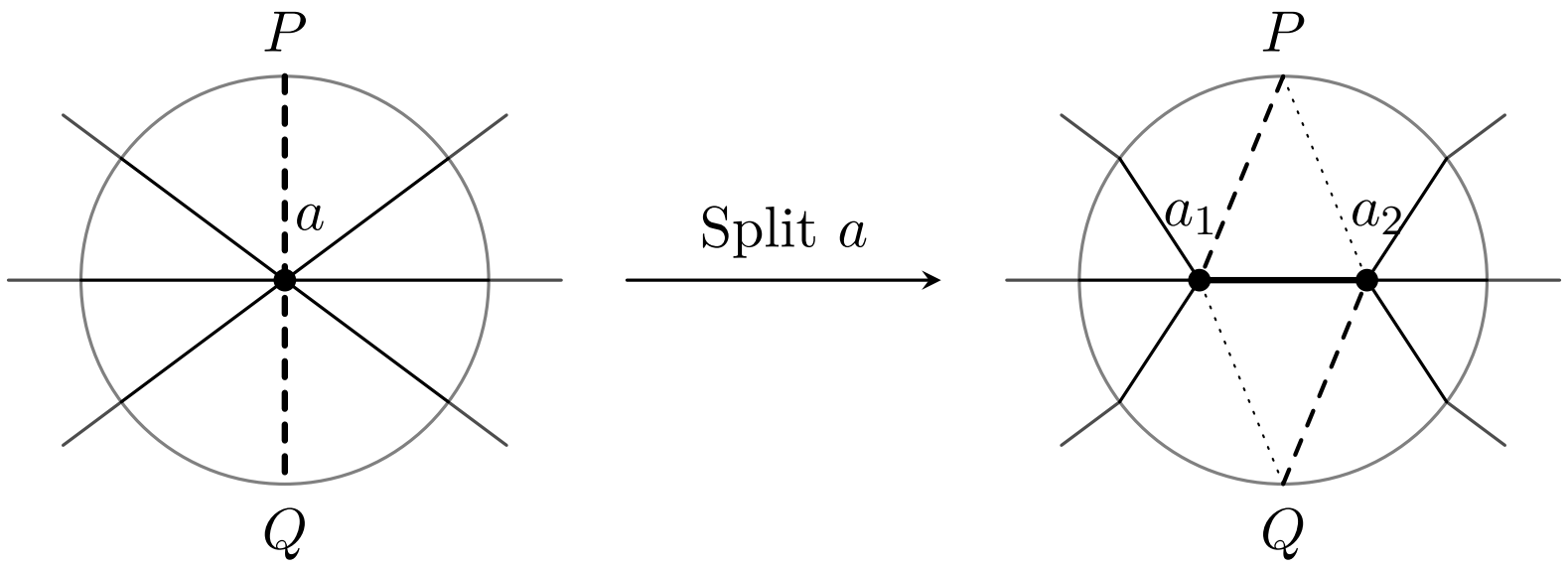
\begin{figure}[t]
\centering
\begin{tikzpicture}[scale=.93,line cap=round,semithick,>=stealth,every node/.style={font=\small}]
\foreach \x in {0,7.15}{
  \begin{scope}[xshift=\x cm]
    \draw[gray] (0,0) circle (1.46);
    \node[above] at (0,1.48) {$P$};
    \node[below] at (0,-1.48) {$Q$};
    \foreach \s in {-1,1}{
      \foreach \t in {-0.64,0,.64}{
        \draw[black!70] ({1.46*\s*cos(\t r)},{1.46*sin(\t r)})--({1.98*\s*cos(\t r)},{1.98*sin(\t r)});
      }
    }
  \end{scope}}
\foreach \s in {-1,1}{
  \foreach \t in {-.64,0,.64}{
    \draw (0,0)--({1.46*\s*cos(\t r)},{1.46*sin(\t r)});
    \draw ({7.15+.6*\s},0)--({7.15+1.46*\s*cos(\t r)},{1.46*sin(\t r)});
  }}
\draw[very thick,dashed] (0,1.46)--(0,-1.46);
\draw[->] (2.45,0)--(4.70,0) node[midway,above]{Split $a$};
\draw[very thick] (6.55,0)--(7.75,0);
\draw[thick,dashed] (7.15,1.46)--(6.55,0) (7.15,-1.46)--(7.75,0);
\draw[thin,dotted] (7.15,1.46)--(7.75,0) (7.15,-1.46)--(6.55,0);
\foreach \x in {0,6.55,7.75} \fill (\x,0) circle (2.3pt);
\node at (.18,.45) {$a$};
\node at (6.49,.45) {$a_1$};
\node at (7.83,.45) {$a_2$};
\end{tikzpicture}
\caption{Splitting $a$. Dotted segments show the alternative connections at $P$ and $Q$.}\label{fig:root}
\end{figure}

Suppose first that $m=1$, and let $a$ be the retained root. By Claims~\ref{cl:large} and~\ref{cl:close}, $1\le\beta\le2$ and every target is close to $a$.
If $y$ is the only target, add $ay$ if it is absent. Only the endvertices of $ay$ can then be deficient, contrary to Lemma~\ref{lem:marks} since $n_J\le23$.
Otherwise, $\beta=2$ and there are two targets $y$ and $z$. Each has lost exactly one root edge and hence has degree six in $J$. Choose curves from $a$ to $y$ and $z$ as above, even if one or both targets are adjacent to $a$.

If the terminal faces coincide, place a new vertex $b$ in that face and join it to $y$ and $z$ there. Draw $ab$ in the same face if it contains $a$, and otherwise across the clean edge used by one of the curves. The three new edges can be drawn to meet only at $b$.

If the terminal faces are distinct, draw the curves to meet only at $a$. Let $P$ and $Q$ be their exit points from a small disk about $a$ containing no other vertex or crossing. These points divide the incident edges into two consecutive groups, one possibly empty (Figure~\ref{fig:root}).
Inside the disk, split $a$ into adjacent vertices $a_1$ and $a_2$, one for each group, preserving the cyclic order.
The curves approach $a_1a_2$ from opposite sides. Thus we may attach each independently to either endvertex without a crossing in the disk. For each target, choose an endvertex not already adjacent to it.
In either case we obtain a simple $1$-planar graph of order $n_J+1=c+2\le23$ in which $y$ and $z$ have degree seven. Only the endvertices of the new edge $ab$ or $a_1a_2$ can be deficient, contrary to Lemma~\ref{lem:marks}.

Now suppose that $m=2$. The retained roots $a$ and $b$ are nonadjacent in $J$. By Claim~\ref{cl:close}, they are close. If $\beta=0$, adding $ab$ contradicts Lemma~\ref{lem:marks} since $n_J\le23$ and only $a$ and $b$ can be deficient.
Claim~\ref{cl:large} now gives $\beta=1$, so $h(C)=2m+\beta=5$. By~\eqref{eq:manual-h}, $17\le c\le37-4\cdot5=17$, so $n_J=19$.
Let $y$ be the unique target. By Claim~\ref{cl:close}, we may label the roots so that $a$ is close to $y$. If possible, choose $a$ on a common face with $y$.
Take curves from $a$ to $b$ and $y$ as above. If their terminal faces coincide, then $b$ and $y$ share a face. By the choice of $a$, the curve to $y$ then lies entirely in that face, so both edges can be drawn there.
Thus we may add $ab$ and, if absent, $ay$ while preserving $1$-planarity.

Triangulate as in the proof of Lemma~\ref{lem:marks}. The graph remains $3$-connected, so the argument after Claim~\ref{cl:connected} excludes parallel edges.
Adding $ab$ gives $\deg(b)\ge4$. Also, $\deg(y)\ge6$ and $\deg(v)\ge7$ for all $16$ vertices $v\notin\{a,b,y\}$.
As in the proof of Lemma~\ref{lem:credit}, $d_0(b)\ge3$. Thus $d_{\mathrm w}(b)=\deg(b)+d_0(b)\ge8$ unless $\deg(b)=4$ and $d_0(b)=3$.
In that case $d_{\mathrm w}(b)=7$ and~\eqref{eq:kite} gives $\tau(b)=2$. Since $d_0(b)=3$, the two true $3$-faces are consecutive at $b$ and share a clean edge $bv$. They form a pair at $v$. This pair supplies the eighth unit. It is counted separately from the degree term at $v$, even if $v=a$ or $v=y$.
By~\eqref{eq:cost},
\[
 12\cdot19-24=204\ge16\cdot11+9+8+\lceil3\deg(a)/2\rceil,
\]
so $\lceil3\deg(a)/2\rceil\le11$ and $\deg(a)\le7$.
The disk bounded by the link of $a$ and not containing $a$ has $18$ vertices. Since $b$ and $y$ lie on the link, all $18-\deg(a)\ge11$ interior vertices have degree at least seven. Lemma~\ref{lem:disk} now gives $\deg(a)\ge8$, a contradiction.\qedhere
\end{claimproof}

\Needspace{6\baselineskip}
We now prove~\eqref{eq:weight} by separating pairs of roots.
For each component $D$ of $F'\setminus S$ that is not light, delete all edges joining distinct parts of $\mathcal P_D$.
At each stage let $p$ be the number of components meeting $S$ and set
\[
 W=\sum_{C\text{ light}}w(C)+\sum_{D\text{ not light}}\min\Bigl\{w(D),\sum_{Y\in\mathcal P_D}\sigma(Y)\Bigr\}.
\]
Here $C$ and $D$ range over the components of $F'\setminus S$ whose vertices remain. We compute scores from the remaining root edges.
Initially $p\ge1$ since $S\ne\emptyset$, and $W=\sum_C w(C)$ by Claim~\ref{cl:parts}.
We show that $W+24p$ never decreases.

Choose a remaining light component $C$ of minimum order and roots $x,y\in S_C$ as in Claim~\ref{cl:separate}.
Delete $V(C)$ and let $X$ be a minimum $xy$-edge cut in the remaining graph.
This graph is a subgraph of $F'\setminus V(C)$, so $|X|\le2$, with $X=\emptyset$ if $c\le15$.
Delete $X$ and every light component containing an endvertex of an edge in $X$.
If $X$ contains an edge of $D[Y]$ for some $Y\in\mathcal P_D$, delete $V(D)$.
Each surviving $D[Y]$ is intact, as is each surviving light component together with its root edges.
The roots $x$ and $y$, previously joined through $C$, are now separated.
Since no root is deleted, $p$ increases by at least one.

It suffices to show that $W$ decreases by at most $24$.
If $c\le15$, only $C$ is deleted and $w(C)\le14$ by Claim~\ref{cl:order}.
Otherwise $c\ge17$ since $c$ is odd, so $w(C)\le6$.
Suppose $uv\in X$ lies in $D[Y]$.
Deleting $X$ separates $u$ and $v$, since restoring $uv$ reconnects $x$ and $y$.
By~\eqref{eq:parts}, at least two edges of $D[Y]$ cross the resulting partition of $Y$. All such edges lie in $X$, so they exhaust it.
As in the proof of Claim~\ref{cl:parts}, $|Y|\ge4$.
Since $D$ has odd order, $|V(D)|\ge5$ and $w(D)\le18$.
Only $C$ and $D$ are deleted, so $W$ decreases by at most $6+18=24$.
If no edge of $X$ lies within a part, each edge of $X$ meets a light component or joins a root to a part $Y\in\mathcal P_D$.
By minimality of $c$, each such light component has weight at most six.
Deleting a root edge at $Y$ reduces $h(Y)$ by at most one and $I(Y)$ by at most three, since $g(j)-g(j-1)\le3$ for $j\ge1$.
Hence each such deletion reduces $\sigma(Y)$ and the contribution of $D$ by at most $3+4=7$.
In this case $W$ decreases by at most $6+2\cdot7=20$.

\Needspace{5\baselineskip}
Repeat until no light component remains.
Then $W$ is at most the sum of the remaining scores. Each remaining $D[Y]$ is connected by~\eqref{eq:parts}.
In a component with at most one root, $I(Y)=0$ and $h(Y)\le2$ for each part $Y$, so $\sigma(Y)=0$.
In a component with $b\ge2$ roots, the scores sum to at most $24(b-2)\le24(b-1)$ by Claim~\ref{cl:budget}.
Summing over the $p$ components meeting $S$ gives $W\le24(s-p)$.
Since $W+24p$ never decreases, we obtain
\[
 \sum_C w(C)+24\le W+24p\le24(s-p)+24p=24s.
\]
This proves~\eqref{eq:weight}.
Substituting this bound into~\eqref{eq:GE} gives
\[
 n-23(q-s)\ge24s-24(s-1)=24
\]
for every nonempty $S\subseteq V(G)$.
We have already treated $S=\emptyset$.
Thus $|M|\ge\frac{11n+12}{23}$ by Lemma~\ref{lem:tb}.
For each integer $t\ge4$, the construction of Biedl and Wittnebel~\cite[Lemma~9]{BW} gives a simple $1$-planar graph of order $n=23t+1$ and minimum degree $7$ with matching number at most $11t+1=\frac{11n+12}{23}$.
Hence equality holds for these graphs.
\end{proof}

\begingroup
\edef\bodybaselineskip{\the\baselineskip}
\renewcommand{\bibfont}{\small\setlength{\baselineskip}{\bodybaselineskip}}
\setlength{\bibsep}{0pt}
\hypersetup{urlcolor=black}
\renewcommand{\bibsection}{%
  \par\addvspace{20pt}%
  \section*{\pdfbookmark[1]{References}{bibliography}\refname}}
\renewcommand{\bibpreamble}{\enlargethispage*{\baselineskip}}

\endgroup
\end{document}